\documentclass[11pt]{amsart}
\usepackage[T1]{fontenc}
\usepackage[utf8]{inputenc}
\usepackage{geometry}
\usepackage{amssymb, amsmath, amsthm, mathtools}
\usepackage[mathscr]{euscript}
\usepackage{hyperref}
\hypersetup{colorlinks=true,linktocpage=true,hidelinks,hypertexnames=false}
\newtheorem{theorem}{Theorem}[section]
\newtheorem{lemma}[theorem]{Lemma}
\theoremstyle{definition}
\newtheorem{definition}[theorem]{Definition}
\newtheorem{example}[theorem]{Example}
\newtheorem{remark}[theorem]{Remark}
\numberwithin{equation}{section}
\newcommand{\fie}{\mathbb{F}}
\newcommand{\End}{\operatorname{End}}
\newcommand{\Jac}{\operatorname{Jac}}
\newcommand{\Span}{\operatorname{span}}
\newcommand{\Tor}{\operatorname{Tor}}
\newcommand{\cA}{\mathcal{A}}
\newcommand{\cF}{\mathcal{F}}
\newcommand{\cU}{\mathcal{U}}
\newcommand{\Q}{\mathbb{Q}}

\begin{document}
\title[Finite-dimensional approximation over universal localizations]{Finite-dimensional approximation over universal localizations of free algebras, with applications to subspace configurations}

\author{Daniel J. F. Fox}
\address{Departamento de Matem\'atica Aplicada, Escuela T\'ecnica Superior de Arquitectura, Universidad Polit\'ecnica de Madrid, Madrid, Espa\~na}
\email{daniel.fox@upm.es}

\date{December 16, 2026}
\begin{abstract}
Let $\Lambda$ be a universal localization of a free associative algebra at finitely many affine pencils with surjective coefficient maps. In any left or right $\Lambda$-module, the action of a finite subset of $\Lambda$ on a finite-dimensional subspace can be reproduced in a finite-dimensional $\Lambda$-module, with an explicit dimension bound. Equivalently, finite-dimensional quotients separate points of every finitely presented $\Lambda$-module. If a universal localization of a free algebra at finitely many matrices has this approximation property, every finitely presented module over it contains a finitely generated free submodule of finite codimension meeting a prescribed finite-dimensional subspace trivially, extending a theorem of Lewin. The polygon algebras $\cA_m$ of Berenstein and Retakh are presented as localizations at affine polynomials to establish their approximation property and give, via Cohn's theory, an alternative proof of the canonical embeddings in free skew fields established by Ramani. The property holds also for the algebras $R_n^m$ ($2\leq n\leq m$) whose right modules correspond to configurations of $m$ subspaces any $n$ of which give a direct sum decomposition of the ambient space. For $m>n\geq2$, $R_n^m\cong M_n(A_n^m)$, where the normalized configuration algebra $A_n^m$ embeds in a free skew field and its abelianization is the coordinate ring of the moduli space of $m$ ordered points in linear general position in $\mathbb P^{n-1}$ modulo projective equivalence. For $m>2$, $A_2^m(\Q)$ is a free factor of $\cA_m$.
\end{abstract}

\maketitle

\section{Introduction}\label{introduction}
A universal localization of a free associative algebra is obtained by adjoining formal inverses of square matrices. If the matrices are invertible over the free skew field, the canonical homomorphism from the localization to that field need not be injective. A product of endomorphisms of an infinite-dimensional vector space can be invertible although its factors are not, so identities valid in skew fields need not follow from the inverse relations. Cohn's factor-inverting criterion \cite[Proposition 7.5.9]{Cohn} gives sufficient conditions for injectivity.

Let $T_r=\fie\langle x_1,\ldots,x_r\rangle$ be a free algebra over a field $\fie$ and let $\Lambda$ be its universal localization at finitely many affine matrix pencils having surjective coefficient maps. By Theorem \ref{pencilapprox}, for every left or right $\Lambda$-module $V$, every finite-dimensional subspace $D\subset V$, and every finite subset $S\subset\Lambda$, the action of $S$ on $D$ is reproduced in a finite-dimensional $\Lambda$-module in the sense of Definition \ref{finiteapprox}. By Lemma \ref{moduleapprox}, this property is equivalent to separation of the points of every finitely presented module by homomorphisms to finite-dimensional modules and is stronger than residual finite-dimensionality (strictly so by Example \ref{BSexample}). By Theorem \ref{pencilapprox}, every nonzero element of $\Lambda$ has nonzero image under a representation of dimension bounded in terms of the length of a chosen expression for it. By Remark \ref{mixedquadratic}, the approximation property holds also when finitely many quadratics of the form $1-\ell_1\ell_2$ are inverted in addition to the affine pencils, where $\ell_1,\ell_2$ are affine polynomials with linearly independent homogeneous linear parts.

Lewin proved that every finitely presented module over a free algebra contains a finitely generated free submodule of finite codimension \cite{Lewin}. By Theorem \ref{Lewinextension}, if a universal localization of a free algebra at finitely many matrices has the approximation property, the same holds for its finitely presented modules, and the free submodule can be chosen to meet a prescribed finite-dimensional subspace trivially. By Lemma \ref{Lewinequiv}, for a stably finite universal localization of a free algebra at finitely many full matrices, the approximation property is equivalent to the existence of a finitely generated free submodule of finite codimension in every finitely presented module. This raises the question whether stable finiteness alone implies the approximation property for such localizations.

Evaluation of noncommutative rational functions on matrices is classical in the theory of free skew fields \cite{Amitsur,Cohn,Volcic}. The approximation property established here concerns modules over the universal localization itself, without assuming its embeddability in a skew field. By Theorem \ref{generalrfd}, for universal localizations of free algebras at finitely many full matrices, stable finiteness, residual finite-dimensionality, and injectivity of the canonical homomorphism to the free skew field are equivalent. The proof uses Cohn's factor-inverting criterion and matrix evaluation of rational functions.

By Theorem \ref{BRinjective}, the polygon algebras $\cA_m$ of Berenstein and Retakh \cite{BR} have the approximation property, with an explicit dimension bound. The presentation in Lemma \ref{fanpresentation} as a localization at affine polynomials is used, together with Cohn's theory, to give an alternative proof of the canonical embedding of $\cA_m$ into the universal skew field of the triangle group algebra of each triangulation, established in \cite[Theorem 6.6.2 and Proposition 6.15.1]{Ramani}. A second application concerns the algebras $R_n^m$ whose right modules correspond to configurations of $m$ subspaces any $n$ of which give a direct sum decomposition of the ambient space. For $m>n\geq2$, the algebra $R_n^m$ is isomorphic to $M_n(A_n^m)$ by Theorem \ref{matrixstructure}, where $A_n^m$ is a universal localization of a free algebra. Both algebras have the approximation property by Theorem \ref{configtheorem}. By Theorem \ref{freeproduct}, $A_2^m(\Q)$ is a free factor of $\cA_m$ for $m>2$, and by Theorem \ref{configabelianization}, the abelianization of $A_n^m$ is the coordinate ring of the moduli space of $m$ ordered points in linear general position in $\mathbb P^{n-1}$ modulo projective equivalence ($M_{0,m}$ for $n=2$). By Theorem \ref{simpleconfigurations}, if $\fie$ is infinite and $(n-1)(m-n-1)\geq2$, for every $d\geq1$ there are simple subspace configurations of type $(n,m)$ with scalar endomorphisms and ambient dimension $nd$.

The starting point of this article was the material in Section \ref{configurationalgebrasection}, which I had developed while a student in 2001.

\section{Finite-dimensional approximation}
Throughout, $\fie$ is an arbitrary field. An algebra is an associative unital $\fie$-algebra, not necessarily finite-dimensional. Homomorphisms of algebras are unital, modules are unital, and dimension means dimension over $\fie$ unless another field is specified. An algebra $H$ is \emph{residually finite-dimensional} if for every nonzero $h\in H$ there are an integer $d\geq1$ and a homomorphism $\rho\colon H\to M_d(\fie)$ such that $\rho(h)\ne0$. It is \emph{stably finite} if, for every $d\geq1$, every pair $P,Q\in M_d(H)$ with $PQ=I_d$ satisfies $QP=I_d$. A residually finite-dimensional algebra $H$ is stably finite. Indeed, if $PQ=I_d$ and $\rho\colon H\to M_n(\fie)$ is a homomorphism, then $\rho(P)\rho(Q)=I_{dn}$ in $M_{dn}(\fie)$, hence $\rho(Q)\rho(P)=I_{dn}$, so every entry of $QP-I_d$ is in the kernel of every such $\rho$.

\begin{definition}\label{finiteapprox}
An algebra $H$ has the \emph{finite-dimensional approximation property for left modules} if, for every left $H$-module $V$, every finite-dimensional subspace $D\subset V$, and every finite subset $S\subset H$, there are a finite-dimensional left $H$-module $E$ and an injective $\fie$-linear map
\begin{align}\label{partialaction}
\theta\colon D+\sum_{a\in S}aD\longrightarrow E
\end{align}
such that $\theta(av)=a\theta(v)$ for all $a\in S$ and $v\in D$. The property for right modules is defined analogously using right $H$-modules $V$ and $E$, the domain $D+\sum_{a\in S}Da$, and the condition $\theta(va)=\theta(v)a$ for all $a\in S$ and $v\in D$. An algebra has the \emph{finite-dimensional approximation property} if it has this property for left modules and for right modules.
\end{definition}
The domain of $\theta$ in \eqref{partialaction} is a subspace of $V$ that need not be a submodule, and $\theta$ is not required to be the restriction of a homomorphism defined on $V$.

\begin{lemma}\label{moduleapprox}
For an algebra $H$ the following are equivalent.
\begin{enumerate}
\item\label{ma1} $H$ has the finite-dimensional approximation property for left modules.
\item\label{ma2} For every finitely presented left $H$-module $M$ and every nonzero $u\in M$ there are a finite-dimensional left $H$-module $E$ and a homomorphism $\phi\colon M\to E$ such that $\phi(u)\ne0$.
\end{enumerate}
If these conditions hold, $H$ is residually finite-dimensional. The same assertions hold for right modules.
\end{lemma}
\begin{proof}
Suppose \eqref{ma1}. Let $M$ be presented by generators $v_1,\ldots,v_p$ and relations $\sum_{i=1}^pa_{ki}v_i=0$ for $1\leq k\leq n$, and let $u=\sum_{i=1}^pb_iv_i$ be nonzero. Apply Definition \ref{finiteapprox} to $V=M$, $D=\Span\{v_1,\ldots,v_p\}$, and $S=\{a_{ki}:1\leq k\leq n,\ 1\leq i\leq p\}\cup\{b_i:1\leq i\leq p\}$. Since $\sum_{i=1}^pa_{ki}\theta(v_i)=\theta\bigl(\sum_{i=1}^pa_{ki}v_i\bigr)=0$ for every $k$, there is a homomorphism $\phi\colon M\to E$ with $\phi(v_i)=\theta(v_i)$ for every $i$. Then $\phi(u)=\sum_{i=1}^pb_i\theta(v_i)=\theta(u)$, which is nonzero because $\theta$ is injective.

Suppose \eqref{ma2}, and let $V$, $D$, and $S$ be as in Definition \ref{finiteapprox}. Choose a basis $w_1,\ldots,w_q$ of $W=D+\sum_{a\in S}aD$ whose first $p$ vectors form a basis of $D$, and write $aw_i=\sum_{l=1}^qc_{ail}w_l$ for $a\in S$ and $1\leq i\leq p$. Let $M$ be the left $H$-module with generators $u_1,\ldots,u_q$ and relations $au_i=\sum_{l=1}^qc_{ail}u_l$ for $a\in S$ and $1\leq i\leq p$, and let $U\subset M$ be the span of $u_1,\ldots,u_q$. There is a homomorphism $M\to V$ sending $u_i$ to $w_i$ for every $i$, so $u_1,\ldots,u_q$ are linearly independent. If $\phi_1,\ldots,\phi_{t}$ are homomorphisms from $M$ to finite-dimensional modules and $U_t=U\cap\bigcap_{s=1}^{t}\ker\phi_s$ is nonzero, then by \eqref{ma2} there is a homomorphism $\phi_{t+1}$ from $M$ to a finite-dimensional module that is nonzero on a chosen nonzero vector of $U_t$, and $\dim U_{t+1}<\dim U_t$. Hence there are finitely many homomorphisms $\phi_s\colon M\to E_s$, $1\leq s\leq t$, to finite-dimensional modules with $U\cap\bigcap_{s=1}^t\ker\phi_s=0$. Their direct sum $\phi\colon M\to E=\bigoplus_{s=1}^tE_s$ is injective on $U$. The linear map $\theta\colon W\to E$ with $\theta(w_i)=\phi(u_i)$ for $1\leq i\leq q$ is therefore injective, and for $a\in S$ and $1\leq i\leq p$,
\begin{align}\label{partialcheck}
\theta(aw_i)=\sum_{l=1}^qc_{ail}\phi(u_l)=\phi(au_i)=a\theta(w_i).
\end{align}
By linearity $\theta(av)=a\theta(v)$ for all $a\in S$ and $v\in D$, which is \eqref{ma1}.

The regular left module $H$ is finitely presented. If $h\in H$ is nonzero and $\phi\colon H\to E$ is a homomorphism to a finite-dimensional module with $\phi(h)\ne0$, then $h\phi(1)=\phi(h)\ne0$, so the image of $h$ in $\End_\fie(E)$ is nonzero. Hence $H$ is residually finite-dimensional. The proof for right modules is the same.
\end{proof}

In the condition of Reyes \cite[Definition 3.10]{Reyes}, the points of every finitely generated module are separated by homomorphisms to finite-dimensional modules. A residually finite-dimensional algebra $H$ is locally embeddable into finite-dimensional algebras (LEF) \cite{Ziman,ST}, because every finite-dimensional subspace of $H$ is mapped injectively by a direct sum of finitely many finite-dimensional representations, preserving products whenever the factors and their product belong to the subspace. Thus, for modules on a fixed side, the condition of Reyes implies the approximation property on that side, which implies residual finite-dimensionality, which implies LEF. The first implication is strict. Let $T_2=\fie\langle x,y\rangle$, which has the approximation property by Theorem \ref{pencilapprox}, and let $I\subset T_2$ be the two-sided ideal generated by $xy-1$. Let $\sigma$ and $\sigma'$ be the operators on a vector space with basis $(v_i)_{i\geq0}$ such that $\sigma v_i=v_{i+1}$, $\sigma'v_{i+1}=v_i$, and $\sigma'v_0=0$, so that $\sigma'\sigma=1\ne\sigma\sigma'$. Since $x\mapsto\sigma'$, $y\mapsto\sigma$ is a representation of $T_2/I$, the element $yx-1$ is not in $I$. If $\phi$ is a homomorphism from the cyclic left $T_2$-module $T_2/I$ to a finite-dimensional module, its image is a finite-dimensional $T_2/I$-module, on which $xy=1$ implies $yx=1$. Hence $\phi(yx-1+I)=0$, so the points of the finitely generated module $T_2/I$ are not separated, and $T_2$ does not satisfy the condition of Reyes. The second implication is strict by Example \ref{BSexample}.

\begin{example}\label{BSexample}
Let $\Gamma$ be the group with generators $a,t$ and the relation $tat^{-1}=a^2$, let $\Gamma_0$ be the subgroup generated by $a$, and let $g=t^{-1}at$. Then $g^2=a$. The homomorphism $\Gamma\to GL_2(\Q)$ sending $a$ to $\left(\begin{smallmatrix}1&1\\0&1\end{smallmatrix}\right)$ and $t$ to $\left(\begin{smallmatrix}2&0\\0&1\end{smallmatrix}\right)$ is injective. Indeed, the relations $ta=a^2t$ and $at^{-1}=t^{-1}a^2$ permit every element to be written in the form $t^{-p}a^kt^q$ with $p,q\geq0$ and $k\in\mathbb Z$. The image of this element is $\left(\begin{smallmatrix}2^{q-p}&2^{-p}k\\0&1\end{smallmatrix}\right)$, which is the identity only if $p=q$ and $k=0$. The image of $g$ is $\left(\begin{smallmatrix}1&1/2\\0&1\end{smallmatrix}\right)$, so $g\notin\Gamma_0$. The image of $\Gamma$ consists of invertible matrices over $\mathbb Z[1/2]$. Every matrix in the image other than the identity remains distinct from the identity under reduction modulo a suitable odd prime, so $\Gamma$ is residually finite. For a nonzero $h\in\fie\Gamma$ there is a finite quotient of $\Gamma$ in which the elements of the support of $h$ have distinct images, and $h$ acts nontrivially on the group algebra of that quotient. Hence $\fie\Gamma$ is residually finite-dimensional. The left module $M=\fie\Gamma/\fie\Gamma(a-1)$ is finitely presented, and the image $u$ of $g-1$ in $M$ is nonzero because $g\notin\Gamma_0$. Let $\phi\colon M\to E$ be a homomorphism to a finite-dimensional module. The vector $v=\phi(1+\fie\Gamma(a-1))$ is fixed by $a$. The subspace of $E$ fixed by $g$ is contained in the subspace fixed by $g^2=a$, and the two have the same dimension because $g$ is conjugate to $a$. Hence $gv=v$ and $\phi(u)=0$. By Lemma \ref{moduleapprox}, $\fie\Gamma$ does not have the finite-dimensional approximation property for left modules.
\end{example}

Let $T=T_r=\fie\langle x_1,\ldots,x_r\rangle$ and let $\Sigma=\{L_1,\ldots,L_s\}$ be a finite set of square matrices over $T$, with $L_j\in M_{k_j}(T)$ for $1\leq j\leq s$. The \emph{universal localization} $T_\Sigma$ is the algebra generated by $x_1,\ldots,x_r$ and the entries of matrices $Z_j$ of size $k_j$, $1\leq j\leq s$, subject to the relations $L_jZ_j=Z_jL_j=I_{k_j}$. It comes with a homomorphism $T\to T_\Sigma$ through which a homomorphism $T\to H$ to an algebra $H$ factors uniquely if and only if the image of each $L_j$ is invertible over $H$. For a square matrix $B$ of size $k$ over $T$ and operators $X_1,\ldots,X_r$ on a vector space $V$, let $B(X)$ be the operator on the space $V^{\oplus k}$ of columns obtained by evaluating its entries under $x_i\mapsto X_i$. A left $T_\Sigma$-module is a vector space $V$ with operators $X_1,\ldots,X_r$ such that $L_j(X)$ is invertible for every $1\leq j\leq s$. The entries of $Z_j$ act by the entries of $L_j(X)^{-1}$.

An \emph{affine pencil} of size $k$ is a matrix $L=A_0+\sum_{i=1}^rA_ix_i\in M_k(T)$ with $A_0,\ldots,A_r\in M_k(\fie)$. Its \emph{coefficient map} is the linear map $\fie^r\to M_k(\fie)$ sending $(c_1,\ldots,c_r)$ to $\sum_{i=1}^rc_iA_i$. An affine pencil of size $1$ is an affine polynomial, and its coefficient map is surjective if and only if it is not constant. For operators $X_1,\ldots,X_r$ on a vector space $E$, write $L(X)=A_0\otimes1+\sum_{i=1}^rA_i\otimes X_i\in M_k(\fie)\otimes\End_\fie(E)=\End_\fie(E^{\oplus k})$.

\begin{lemma}\label{completion}
Let $L_1,\ldots,L_s$ be affine pencils, $L_j=A_{j0}+\sum_{i=1}^rA_{ji}x_i$ of size $k_j$, with surjective coefficient maps. Let $V$ be a vector space with operators $X_1,\ldots,X_r$ such that $L_j(X)$ is injective on $V^{\oplus k_j}$ for $1\leq j\leq s$. Let $D\subset E\subset V$ be finite-dimensional subspaces with $X_iD\subset E$ for $1\leq i\leq r$, and let $\mathscr X$ be the affine space of $r$-tuples $Y=(Y_1,\ldots,Y_r)$ of operators on $E$ with $Y_i|_D=X_i|_D$ for $1\leq i\leq r$. Then
\begin{align}\label{deltadef}
\delta(Y)=\prod_{j=1}^s\det L_j(Y)
\end{align}
is a nonzero polynomial in affine coordinates on $\mathscr X$, of degree at most $(\dim E-\dim D)\sum_{j=1}^sk_j$. In particular, if $\fie$ is infinite there is $Y\in\mathscr X$ such that $L_j(Y)$ is invertible on $E^{\oplus k_j}$ for $1\leq j\leq s$.
\end{lemma}
\begin{proof}
Let $H_D\subset\End_\fie(E)$ be the subspace of operators vanishing on $D$. The affine space $\mathscr X$ is nonempty, its space of translations is $H_D^r$, and $\delta_j(Y)=\det L_j(Y)$ is a polynomial in affine coordinates on $\mathscr X$. Fix $j$ and $Y^0\in\mathscr X$. The restriction of $L_j(X)$ to $D^{\oplus k_j}$ is an injective linear map into $E^{\oplus k_j}$. Let $G_j$ be an automorphism of $E^{\oplus k_j}$ extending it. Since $L_j(Y^0)$ and $L_j(X)$ agree on $D^{\oplus k_j}$, the operator $G_j-L_j(Y^0)$ vanishes on $D^{\oplus k_j}$, that is, it belongs to $M_{k_j}(\fie)\otimes H_D$. Because the coefficient map of $L_j$ is surjective, there are $U_1,\ldots,U_r\in H_D$ with
\begin{align}\label{solveextension}
\sum_{i=1}^rA_{ji}\otimes U_i=G_j-L_j(Y^0).
\end{align}
Then $Y=(Y_i^0+U_i)_{i=1}^r$ belongs to $\mathscr X$ and $L_j(Y)=G_j$, so $\delta_j(Y)\ne0$. Hence each $\delta_j$ is a nonzero polynomial, and so is their product $\delta$. In a basis of $E^{\oplus k_j}$ that begins with a basis of $D^{\oplus k_j}$, the first $k_j\dim D$ columns of the matrix of $L_j(Y)$ are those of the restriction of $L_j(X)$ to $D^{\oplus k_j}$, which do not depend on $Y$, and the entries of the remaining $k_j(\dim E-\dim D)$ columns are affine functions of $Y$. Hence the degree of $\delta_j$ is at most $k_j(\dim E-\dim D)$.
\end{proof}

For pencils of size $1$, the proof of Lemma \ref{completion} reduces to extending an injective linear map $D\to E$ to an automorphism of $E$. This is a linear analogue of the extension of partial permutations in the proof of the theorem of Hall on finitely generated subgroups of free groups \cite{Hall}. Lemma \ref{completion} does not require surjectivity of the operators $L_j(X)$.

An \emph{expression} for an element $h\in T_\Sigma$ is a finite formal $\fie$-linear combination of distinct words in the letters $x_i$ for $1\leq i\leq r$ and $(Z_j)_{ab}$ for $1\leq j\leq s$ and $1\leq a,b\leq k_j$, with nonzero coefficients, whose image in $T_\Sigma$ equals $h$. The empty word and the empty combination are allowed. The \emph{length} of an expression is the sum of the lengths of its words, independently of their coefficients.

\begin{theorem}\label{pencilapprox}
Let $\Sigma=\{L_1,\ldots,L_s\}$ be a finite set of affine pencils over $T=T_r$ with surjective coefficient maps, with $L_j$ of size $k_j$, and let $k=\max\{1,k_1,\ldots,k_s\}$.
\begin{enumerate}
\item\label{pa1} The algebra $T_\Sigma$ has the finite-dimensional approximation property for left modules and for right modules.
\item\label{pa2} Let $h\in T_\Sigma$ be nonzero with an expression of length $\lambda$, and let $d=(r+1)(1+k\lambda)$. If $\fie$ is infinite put $e=1$. If $\fie$ has $q$ elements let $e\geq1$ be an integer with $q^e>r(1+k\lambda)\sum_{j=1}^sk_j$. Then there is a homomorphism $\rho\colon T_\Sigma\to M_n(\fie)$ with $\rho(h)\ne0$ and $n\leq ed$.
\end{enumerate}
\end{theorem}
\begin{proof}
Let $V$ be a left $T_\Sigma$-module with operators $X_1,\ldots,X_r$, and let $D$ and $S$ be as in Definition \ref{finiteapprox}. Fix a basis of $D$ and an expression for each element of $S$. For each basis vector $v$ and each word $\omega$ occurring in the chosen expressions, compute $\omega v$ by applying the letters of $\omega$ successively, beginning with the rightmost. Each step is the application of a letter to a vector $w\in V$. If the letter is $x_i$ the result is $X_iw$. If the letter is $(Z_j)_{ab}$ the result is the component $y_a$ of the column $y=L_j(X)^{-1}\iota_b(w)\in V^{\oplus k_j}$, where $\iota_b(w)$ is the column with $w$ in position $b$ and zero elsewhere. Let $W\subset V$ be the span of the basis vectors of $D$, the results of all steps, and the components of each column $L_j(X)^{-1}\iota_b(w)$ occurring in a step of the second kind. Then $W$ is finite-dimensional and contains $D+\sum_{a\in S}aD$. Let
\begin{align}\label{sizebound}
&E=W+\sum_{i=1}^rX_iW, &&\dim E\leq(r+1)\dim W.
\end{align}

If $\fie$ is infinite let $\mathbb K=\fie$ and $e=1$. If $\fie$ has $q$ elements let $\mathbb K$ be an extension of $\fie$ of degree $e$, where
\begin{align}\label{degreebound}
q^e>(\dim E-\dim W)\sum_{j=1}^sk_j.
\end{align}
By Lemma \ref{completion}, applied to $W\subset E$, the polynomial $\delta$ of \eqref{deltadef} is nonzero, and when $\fie$ is finite its degree is less than $q^e$. A nonzero polynomial over $\mathbb K$ of total degree less than $q^e$ has a nonzero value at a point with coordinates in $\mathbb K$. Hence in both cases there are $\mathbb K$-linear operators $Y_1,\ldots,Y_r$ on $E_{\mathbb K}=\mathbb K\otimes_\fie E$ that agree with $1\otimes X_i$ on $\mathbb K\otimes_\fie W$ and for which every $L_j(Y)$ is invertible. With these operators $E_{\mathbb K}$ is a left $T_\Sigma$-module of dimension $e\dim E$ over $\fie$. If a step applied to $w$ has result $w'$ in $V$, the same step applied to $1\otimes w$ has result $1\otimes w'$ in $E_{\mathbb K}$. For a step of the first kind this holds because $w\in W$. For a step of the second kind, $y\in W^{\oplus k_j}$, so
\begin{align}\label{inverseoperation}
L_j(Y)(1\otimes y)=1\otimes L_j(X)y=1\otimes\iota_b(w),
\end{align}
where $1\otimes y$ is the column with components $1\otimes y_1,\ldots,1\otimes y_{k_j}$, and hence $L_j(Y)^{-1}(1\otimes\iota_b(w))=1\otimes y$. By induction on the number of letters, $\omega(1\otimes v)=1\otimes\omega v$ for every basis vector $v$ of $D$ and every word $\omega$. Hence the injective linear map $\theta(w)=1\otimes w$ from $D+\sum_{a\in S}aD$ to $E_{\mathbb K}$ satisfies $\theta(av)=a\theta(v)$ for $a\in S$ and $v\in D$, as required in Definition \ref{finiteapprox}.

For \eqref{pa2}, let $V$ be the regular left module, $D=\fie1$, and $S=\{h\}$ with the given expression. At each step at most $k$ vectors are added to a spanning set of $W$, so $\dim W\leq1+k\lambda$. By \eqref{sizebound}, $\dim E\leq d$ and $\dim E-\dim W\leq r\dim W\leq r(1+k\lambda)$, so every $e$ as in \eqref{pa2} satisfies \eqref{degreebound}. Since $h\theta(1)=\theta(h)\ne0$, the element $h$ acts nontrivially on $E_{\mathbb K}$, the dimension of which is at most $ed$.

The isomorphism $T^{\mathrm{op}}\to T$ fixing the $x_i$ reverses words. Together with transposition of the matrices being inverted it induces an isomorphism $(T_\Sigma)^{\mathrm{op}}\to T_{\Sigma'}$, where $\Sigma'=\{L_j^t:1\leq j\leq s\}$. The coefficient maps of the $L_j^t$ are surjective, so the assertion for right modules follows from that for left modules.
\end{proof}

For $D$ and $S$ as in Definition \ref{finiteapprox}, the construction in the proof of Theorem \ref{pencilapprox} gives an approximating module as in Definition \ref{finiteapprox} of dimension at most $e(r+1)\dim D\bigl(1+k\sum_{a\in S}\lambda_a\bigr)$, where $\lambda_a$ is the length of the expression chosen for $a$. Here $e=1$ if $\fie$ is infinite, and if $\fie$ has $q$ elements every $e\geq1$ with $q^e>r\dim D\bigl(1+k\sum_{a\in S}\lambda_a\bigr)\sum_{j=1}^sk_j$ satisfies \eqref{degreebound}. When $\Sigma$ is empty, \eqref{pa1} is, by Lemma \ref{moduleapprox}, the theorem of Lewin on finitely presented modules over free algebras \cite[Corollary to Theorem 2, p.~461]{Lewin}. When $\Sigma=\{x_1,\ldots,x_r\}$ the algebra $T_\Sigma$ is the group algebra of a free group, for which see also \cite[Theorem 4.3]{RR} and \cite{BO}. For $r\geq2$ and $\Sigma\subset\{x_1,\ldots,x_r\}$, the proof of \cite[Lemma 2.3.2]{Ramani} uses a related extension of partial linear actions to obtain a nonzero homomorphism from a nonzero finitely presented module to a finite-dimensional module.

\begin{lemma}\label{linearRFD}
Let $\Sigma=\{\ell_1,\ldots,\ell_s\}$ be a finite set of nonzero affine polynomials in $T_r$. Then $T_\Sigma$ has the finite-dimensional approximation property for left modules and for right modules, and Theorem \ref{pencilapprox}\eqref{pa2} holds with $d=(r+1)(1+\lambda)$ and, when $\fie$ has $q$ elements, $q^e>sr(1+\lambda)$.
\end{lemma}
\begin{proof}
If $\ell_j$ is a nonzero constant, it is invertible in $T_r$, so omitting it from $\Sigma$ does not change $T_\Sigma$. Replacing the letter $(Z_j)_{11}$ by the scalar $\ell_j^{-1}$ in an expression, collecting equal words, and discarding words with coefficient zero gives an expression for the same element of length at most that of the original one. The remaining $\ell_j$ are at most $s$ affine pencils of size $1$ with surjective coefficient maps. Apply Theorem \ref{pencilapprox} with $k=1$.
\end{proof}

The bounds in Theorem \ref{pencilapprox} and Lemma \ref{linearRFD} are stated in terms of the presentation of $T_\Sigma$, and no embedding in the free skew field is used in their proof. For bounds on the size of matrices at which a nonzero noncommutative rational function has a nonzero value, see \cite{DM,IQS,Volcic}.

A square matrix of size $n$ over a ring is \emph{full}
if it cannot be written as the product of an $n\times p$ matrix and a $p\times n$ matrix over the same ring for any $0\leq p<n$ (the product for $p=0$ is the zero matrix). A square matrix that becomes invertible under a homomorphism from the ring to a skew field is full. The universal localization of a free ideal ring $R$ at all its full square matrices is a skew field containing $R$, called the \emph{universal field of fractions} $\cU(R)$ of $R$ \cite[Chapter 7]{Cohn}. For $R=T_r$ the universal field of fractions is called the \emph{free skew field} $\cF_r(\fie)$ on $r$ generators over $\fie$. If $\Sigma$ is a set of full square matrices over $R$, the inclusion of $R$ in $\cU(R)$ extends uniquely to a homomorphism $R_\Sigma\to\cU(R)$, called canonical.

\begin{lemma}\label{stablefaithful}
Let $R$ be a free ideal ring and $\Sigma$ a set of full square matrices over $R$. The canonical homomorphism $R_\Sigma\to\cU(R)$ is injective if and only if $R_\Sigma$ is stably finite. In that case $R_\Sigma$ is a free ideal ring.
\end{lemma}
\begin{proof}
A subring of a skew field is stably finite. Conversely, suppose $R_\Sigma$ is stably finite, and let $\Sigma'$ be the set of all square matrices over $R$ whose images over $R_\Sigma$ are invertible. Then $\Sigma\subset\Sigma'$ and $R_{\Sigma'}$ is canonically isomorphic to $R_\Sigma$ by the universal property of localization. Every element of $\Sigma'$ is invertible over $\cU(R)$, hence full. The set $\Sigma'$ is multiplicative, that is, it contains $1$ and, with $A$ and $B$, every matrix $\left(\begin{smallmatrix}A&C\\0&B\end{smallmatrix}\right)$ over $R$. If $A$ and $B$ are square matrices over $R$ of the same size with $AB\in\Sigma'$, then over $R_\Sigma$ the matrix $A$ has a right inverse and $B$ has a left inverse, so both are invertible by stable finiteness, and $A,B\in\Sigma'$. Thus $\Sigma'$ is factor-inverting. Since the inclusion of $R$ in $\cU(R)$ preserves fullness, the homomorphism $R_{\Sigma'}\to\cU(R)$ is injective by \cite[Proposition 7.5.9(ii)]{Cohn}, and $R_{\Sigma'}$ is a free ideal ring by \cite[Theorem 7.11.7]{Cohn}.
\end{proof}

\begin{theorem}\label{generalrfd}
Let $\Sigma=\{L_1,\ldots,L_s\}$ be a finite set of full square matrices over $T=T_r$. The following are equivalent.
\begin{enumerate}
\item\label{gr1} $T_\Sigma$ is stably finite.
\item\label{gr2} The canonical homomorphism $T_\Sigma\to\cF_r(\fie)$ is injective.
\item\label{gr3} $T_\Sigma$ is residually finite-dimensional.
\end{enumerate}
If they hold, for every nonzero $h\in T_\Sigma$ there are $n\geq1$ and a homomorphism $\rho\colon T_\Sigma\to M_n(\fie)$ with $\rho(h)$ invertible, and there is a finite-dimensional simple left $T_\Sigma$-module on which $h$ acts nontrivially. In particular $\Jac(T_\Sigma)=0$.
\end{theorem}

\begin{proof}
Conditions \eqref{gr1} and \eqref{gr2} are equivalent by Lemma \ref{stablefaithful}, and \eqref{gr3} implies \eqref{gr1}. It remains to deduce from \eqref{gr2} the existence of $\rho$ with $\rho(h)$ invertible, which implies \eqref{gr3}, and the existence of the simple module.

First, for every full square matrix $F$ over $T$ there are $n\geq1$ and $X\in M_n(\fie)^r$ with $F(X)$ invertible. By linearization \cite[Section 5.8]{Cohn} there are an affine pencil $L=A_0+\sum_{i=1}^rA_ix_i$ of size $k$ and invertible matrices $P,Q$ over $T$ with $P\operatorname{diag}(F,I)Q=L$, where the identity block has size $k$ minus the size of $F$. Then $L$ is full, and $F(X)$ is invertible if and only if $L(X)$ is. The matrix
\begin{align}\label{homogenize}
\operatorname{diag}\Bigl(x_0,A_0x_0+\sum_{i=1}^rA_ix_i\Bigr)
\end{align}
over $\fie\langle x_0,\ldots,x_r\rangle$ is full, because the homomorphism $x_0\mapsto1$ sends it to the full matrix $\operatorname{diag}(1,L)$. Its entries are linear forms, and it is invertible over the free skew field, so its noncommutative rank in the sense of \cite{IQS} is equal to its size. By \cite[Theorem 1.5]{IQS}, and by \cite[Corollary 1.7(ii)]{IQS} when $\fie$ is a finite field to which that theorem does not apply, there are $n\geq1$ and $X_0,\ldots,X_r\in M_n(\fie)$ at which \eqref{homogenize} is invertible. Then $X_0$ is invertible and $A_0\otimes X_0+\sum_{i=1}^rA_i\otimes X_i=(1\otimes X_0)L(X_0^{-1}X_1,\ldots,X_0^{-1}X_r)$ is invertible.

Second, every $h\in T_\Sigma$ has the form $h=\alpha B^{-1}\beta$, where $B$ is a square matrix over $T$ that is invertible over $T_\Sigma$, $\alpha$ is a row over $T$, and $\beta$ is a column over $T$. This holds for the image of any $h\in T$ with $B=1$ and for $h=(Z_j)_{ab}$ with $B=L_j$. If $h_1=\alpha_1B_1^{-1}\beta_1$ and $h_2=\alpha_2B_2^{-1}\beta_2$, then
\begin{align}\label{realization}
h_1+h_2&=\begin{pmatrix}\alpha_1&\alpha_2\end{pmatrix}\begin{pmatrix}B_1&0\\0&B_2\end{pmatrix}^{-1}\begin{pmatrix}\beta_1\\\beta_2\end{pmatrix},&
h_1h_2&=\begin{pmatrix}\alpha_1&0\end{pmatrix}\begin{pmatrix}B_1&-\beta_1\alpha_2\\0&B_2\end{pmatrix}^{-1}\begin{pmatrix}0\\\beta_2\end{pmatrix}.
\end{align}

Now suppose \eqref{gr2} and let $h=\alpha B^{-1}\beta$ be nonzero. Over $\cF_r(\fie)$ the matrix $B$ is invertible and
\begin{align}\label{schurtest}
B^+=\begin{pmatrix}B&\beta\\\alpha&0\end{pmatrix}
\end{align}
is invertible, because its Schur complement with respect to $B$ is $-h\ne0$. Hence $F=\operatorname{diag}(B,B^+,L_1,\ldots,L_s)$ is invertible over $\cF_r(\fie)$, so it is full. Let $X\in M_n(\fie)^r$ with $F(X)$ invertible. Since every $L_j(X)$ is invertible there is a homomorphism $\rho\colon T_\Sigma\to M_n(\fie)$ with $\rho(x_i)=X_i$. Since $B(X)$ and $B^+(X)$ are invertible, so is the Schur complement $-\alpha(X)B(X)^{-1}\beta(X)=-\rho(h)$.

Finally, let $E=\fie^n$ with $T_\Sigma$ acting through $\rho$. The invertible operator $\rho(h)$ maps every submodule $E'\subset E$ injectively into itself, hence onto itself. For any pair of submodules $E''\subset E'\subset E$, it therefore induces an invertible operator on $E'/E''$. In particular $h$ acts invertibly on every composition factor of $E$, each of which is a finite-dimensional simple module, and $h\notin\Jac(T_\Sigma)$.
\end{proof}

Under the equivalent conditions of Theorem \ref{generalrfd} the algebra $T_\Sigma$ is a domain. Applying Theorem \ref{generalrfd} to the product of any finite collection of nonzero elements gives a single finite-dimensional representation in which the image of each is invertible. The assertion on invertibility is a form of the description of the free skew field by evaluation on matrices, which originates with Amitsur \cite{Amitsur}. See also \cite[Section 7.8]{Cohn}, where the rational identities of the free skew field are related to stable finiteness in Theorem 7.8.3.

\begin{lemma}\label{linearfaithful}
For $\Sigma$ as in Theorem \ref{pencilapprox}, the canonical homomorphism $T_\Sigma\to\cF_r(\fie)$ is injective and $T_\Sigma$ is a free ideal ring.
\end{lemma}
\begin{proof}
Since the coefficient map of $L_j$ is surjective there is $c\in\fie^r$ with $L_j(c)=I_{k_j}$, so $L_j$ is full. By Theorem \ref{pencilapprox} and Lemma \ref{moduleapprox}, $T_\Sigma$ is residually finite-dimensional, hence stably finite. Apply Lemma \ref{stablefaithful}.
\end{proof}

\begin{remark}\label{Cohnalternative}
A \emph{matrix atom} over $T$ is a full noninvertible square matrix such that in every factorization into two square matrices of the same size at least one factor is invertible over $T$. Every nonconstant affine polynomial is an atom by additivity of degree. For any set $\Sigma$ of matrix atoms over $T$, injectivity of the canonical homomorphism $T_\Sigma\to\cF_r(\fie)$ follows from factorization theory alone. Stable association preserves the isomorphism class of the module presented by the matrix \cite[Corollary 0.5.5]{Cohn} and hence preserves atomicity by the characterization of matrix atoms in \cite[Section 3.2]{Cohn}. By \cite[Propositions 0.5.7 and 3.2.9]{Cohn}, complete atomic factorizations of a full matrix have the same factors up to stable association and permutation. Thus the full matrices all of whose atomic factors are stably associated to elements of $\Sigma$ form a multiplicative set closed under passage to square factors. Each of them is invertible over $T_\Sigma$, because the images of stably associated matrices under a homomorphism are stably associated, and a square matrix stably associated to an invertible matrix is invertible \cite[Corollary 0.5.5]{Cohn}. Hence this set is factor-inverting with the same universal localization, and \cite[Proposition 7.5.9]{Cohn} applies. See also \cite[Lemma 3.2.1]{Ramani}. The approximation property and the bounds of Theorem \ref{pencilapprox} are not obtained in this way.
\end{remark}

\begin{example}\label{counterexample}
Let $T=\fie\langle x,y\rangle$, $\Sigma=\{xy\}$, and $z=(xy)^{-1}\in T_\Sigma$. If $\rho\colon T_\Sigma\to M_n(\fie)$ is a homomorphism, then $\rho(x)\rho(y)$ is invertible, hence so are $\rho(x)$ and $\rho(y)$, and $\rho(yzx)=1$. Let $\sigma$ and $\sigma'$ be the shift operators defined after Lemma \ref{moduleapprox}. The assignments $x\mapsto\sigma'$ and $y\mapsto\sigma$ define a $T$-module on which $xy$ acts as the identity, hence a $T_\Sigma$-module on which $z$ acts as the identity and $yzx-1$ acts as $\sigma\sigma'-1\ne0$. Thus $yzx-1$ is a nonzero element in the kernel of every finite-dimensional representation, and $T_\Sigma$ is not residually finite-dimensional. The identity
\begin{align}\label{badpencil}
\begin{pmatrix}1&-x\\0&1\end{pmatrix}\begin{pmatrix}0&x\\y&1\end{pmatrix}=\begin{pmatrix}-xy&0\\y&1\end{pmatrix}
\end{align}
implies that $T_\Sigma$ is also the universal localization of $T$ at the affine pencil $L$ that is the second factor on the left of \eqref{badpencil}. This pencil satisfies $L(1,1)\in GL_2(\fie)$, and the image of its coefficient map has dimension two. Hence in Theorem \ref{pencilapprox} surjectivity of the coefficient maps cannot be replaced by the existence of an invertible scalar specialization. See \cite[Chapter 7]{Cohn} and \cite[Remark 2.5]{BR}.
\end{example}

By linearization \cite[Section 5.8]{Cohn}, every universal localization of $T_r$ at finitely many square matrices is a universal localization at finitely many affine pencils. Example \ref{counterexample} shows that such localizations need not be residually finite-dimensional. Surjectivity of the coefficient map is not preserved by stable association, as adjoining an identity block shows. In contrast to the localization at $xy$ in Example \ref{counterexample}, that at $1-xy$ has the approximation property by Theorem \ref{quadraticcompletion}. The affine pencil
\begin{align}\label{testpencil}
\begin{pmatrix}1&x\\y&1\end{pmatrix}
\end{align}
is invertible exactly when $1-xy$ is invertible, but the image of its coefficient map is two-dimensional.

\begin{theorem}\label{quadraticcompletion}
The universal localization $\Lambda$ of $\fie\langle x,y\rangle$ at $1-xy$ has the finite-dimensional approximation property for left modules and for right modules.
\end{theorem}
\begin{proof}
Let $V$ be a left $\Lambda$-module, with $x$ and $y$ acting as $X$ and $Y$. Let $W\subset E\subset V$ be finite-dimensional subspaces with $XW+YW+YXW\subset E$. Then there are operators $X_1,Y_1$ on $E$ such that $X_1$ agrees with $X$ on $W$, $Y_1$ agrees with $Y$ on $W+XW$, and $1-X_1Y_1$ is invertible. Indeed, let $Y_1$ be an operator on $E$ extending $Y|_{W+XW}$, let $X_0$ be an operator on $E$ extending $X|_W$, and let $E_0=\{u\in E:Y_1u\in W\}$. If $u\in E_0$ and $u=X_0Y_1u$, then $u=XY_1u\in XW$, hence $Y_1u=Yu$ and $u=XYu$, so $u=0$ because $1-XY$ is injective. Thus $1-X_0Y_1$ is injective on $E_0$. Let $G$ be an automorphism of $E$ extending its restriction to $E_0$. The operator $1-X_0Y_1-G$ vanishes on $E_0$, which is the kernel of the composite of $Y_1$ and the quotient map $E\to E/W$. Hence there is an operator $Z$ on $E$, vanishing on $W$, with
\begin{align}\label{quadraticextension}
ZY_1=1-X_0Y_1-G.
\end{align}
Then $X_1=X_0+Z$ agrees with $X$ on $W$ and $1-X_1Y_1=G$.

Let $D$ and $S$ be as in Definition \ref{finiteapprox}. Fix expressions for the elements of $S$ in the letters $x$, $y$, and $z=(1-xy)^{-1}$, and compute their values on a basis of $D$ letter by letter as in the proof of Theorem \ref{pencilapprox}. Let $W$ be the span of the basis, of the results of all steps, and of $Yu$ for every step in which $z$ is applied to a vector $w$ with result $u$. Let $E=W+XW+YW+YXW$, and choose $X_1,Y_1$ by the construction of \eqref{quadraticextension}. With these operators $E$ is a left $\Lambda$-module in which every step has the same result as in $V$. For the letters $x$ and $y$ this holds because they are applied to vectors of $W$. For the letter $z$ it holds because $u$ and $Yu$ belong to $W$, so that
\begin{align}\label{quadraticinverse}
(1-X_1Y_1)u=u-X_1Yu=u-XYu=w.
\end{align}
Hence the inclusion of $D+\sum_{a\in S}aD$ in $E$ has the required properties. The opposite algebra of $\Lambda$ is the universal localization at $1-yx$, which is isomorphic to $\Lambda$ by exchange of $x$ and $y$, so $\Lambda$ has the property for right modules.
\end{proof}

\begin{remark}\label{mixedquadratic}
Let $\Sigma$ consist of finitely many affine pencils over $T_r$ with surjective coefficient maps and finitely many elements $1-\ell_1\ell_2$, where $\ell_1,\ell_2$ are affine polynomials whose homogeneous linear parts are linearly independent. Then $T_\Sigma$ has the finite-dimensional approximation property for left modules and for right modules. Modify the construction in the proof of Theorem \ref{pencilapprox} by including $\ell_2(X)u$ in $W$ whenever $(1-\ell_1\ell_2)^{-1}$ is applied with result $u$, and enlarging $E$ to contain $\ell_2(X)\ell_1(X)W$ for each such element of $\Sigma$. Let $\mathscr X$ be the affine space of extensions to $E$ of the operators $X_i|_W$, $1\leq i\leq r$. By \eqref{quadraticinverse}, these inverse operations are reproduced at every point $Y\in\mathscr X$ at which $1-\ell_1(Y)\ell_2(Y)$ is invertible. An invertible affine change of generators taking $\ell_1,\ell_2$ as the first two generators permits the application of the construction of \eqref{quadraticextension} to their actions, and the actions of the remaining generators on $W$ extend arbitrarily to $E$. The operators so obtained for $\ell_1$ and $\ell_2$ agree with $\ell_1(X)$ on $W$ and with $\ell_2(X)$ on $W+\ell_1(X)W$, so inverting the change of generators gives a point $Y\in\mathscr X$ at which $1-\ell_1(Y)\ell_2(Y)$ is invertible. Hence $\det(1-\ell_1(Y)\ell_2(Y))$ is a nonzero polynomial on $\mathscr X$. By Lemma \ref{completion} the determinant polynomials for the affine pencils in $\Sigma$ are also nonzero. Apply the proof of Theorem \ref{pencilapprox} to their product with all the quadratic determinant polynomials, extending scalars if necessary. The argument applies to the opposite algebra by transposing the pencils and interchanging the factors of the quadratic elements.
\end{remark}

\section{Finitely presented modules}
\begin{lemma}\label{Lewinreduction}
Let $H$ be an algebra such that every finitely presented left $H$-module contains a finitely generated free submodule of finite codimension. Then $H$ has the finite-dimensional approximation property for left modules if and only if $H$ is residually finite-dimensional. The assertion holds also with right in place of left in both the hypothesis and the conclusion.
\end{lemma}
\begin{proof}
By Lemma \ref{moduleapprox}, the approximation property for left modules implies residual finite-dimensionality. Suppose $H$ is residually finite-dimensional. Let $M$ be a finitely presented left $H$-module, $P\subset M$ a free submodule with basis $g_1,\ldots,g_n$ and $\dim M/P<\infty$, and $u\in M$ nonzero. If $u\notin P$, the image of $u$ in $M/P$ is nonzero. If $u\in P$, write $u=\sum_{c=1}^nh_cg_c$ with $h_{c_0}\ne0$. There are a finite-dimensional left $H$-module $E$ and $v\in E$ with $h_{c_0}v\ne0$. Let $\psi\colon P\to E$ be the homomorphism with $\psi(g_{c_0})=v$ and $\psi(g_c)=0$ for $c\ne c_0$. Then $\psi(u)\ne0$, and $\ker\psi$ is a submodule of $M$ of finite codimension not containing $u$. In both cases condition \eqref{ma2} of Lemma \ref{moduleapprox} holds.
\end{proof}

Lemma \ref{Lewinreduction} abstracts the reduction used by Lewin for free algebras \cite{Lewin}.

In the remainder of this section $T=T_r$, $\Sigma$ is a finite set of square matrices over $T$, and $\Lambda=T_\Sigma$. For a free right $T$-module $G$ with basis $e_1,\ldots,e_p$, let $G_{\leq1}$ be the span of the elements $e_c$ and $e_cx_i$ for $1\leq c\leq p$ and $1\leq i\leq r$.

\begin{lemma}\label{degreeonereduction}
Let $M$ be a finitely presented right $\Lambda$-module and $D\subset M$ a finite-dimensional subspace. There are a finite-dimensional subspace $W\subset M$ containing $D$ and a basis $w_1,\ldots,w_p$ of $W$ with the following property. Let $G$ be the free right $T$-module with basis $e_1,\ldots,e_p$, let $\mu\colon G_{\leq1}\to M$ be the linear map with $\mu(e_c)=w_c$ and $\mu(e_cx_i)=w_cx_i$, and let $K=(\ker\mu)T\subset G$ be the right submodule generated by $\ker\mu$. Then the homomorphism of right $\Lambda$-modules
\begin{align}\label{inducedpresentation}
(G/K)\otimes_T\Lambda\longrightarrow M,\qquad(e_c+K)\otimes1\longmapsto w_c,
\end{align}
is an isomorphism.
\end{lemma}
\begin{proof}
Call a finite presentation of a right $\Lambda$-module \emph{linear} if each of its relators is an $\fie$-linear combination of the symbols $g$ and $gx_i$, for $g$ a generator and $1\leq i\leq r$. The presented module is unchanged by either of two operations on a presentation. First, for a generator $g$ and an index $i$, adjoin a generator $g'$ and the relator $g'-gx_i$. Second, for $L\in\Sigma$ of size $k$ and a row $v$ of length $k$ whose entries are generators or zero, adjoin generators $y_1,\ldots,y_k$ and the $k$ entries of $yL-v$ as relators. The second operation does not change the module because $L$ is invertible over $\Lambda$, and in the resulting presentation $y_b=\sum_{a=1}^kv_a(Z)_{ab}$, where $Z=L^{-1}$. After finitely many operations of the first kind, the product of each $y_b$ and each monomial occurring in the entries of $L$ is equal in the module to a generator, so the relators $yL-v$ are congruent, modulo the relators of the first kind, to linear combinations of generators and can be replaced by these.

Let $M$ be presented by generators $g_1,\ldots,g_{p_0}$ and relators $\sum_{c=1}^{p_0}g_c\lambda_{kc}$, for $1\leq k\leq n$, with $\lambda_{kc}\in\Lambda$. Let $d_1,\ldots,d_t$ be a basis of $D$ and write $d_k=\sum_{c=1}^{p_0}g_c\nu_{kc}$ with $\nu_{kc}\in\Lambda$. Fix expressions for the $\lambda_{kc}$ and the $\nu_{kc}$. For every generator $g$ of a presentation and every word $\omega$ in the letters $x_i$ and $(Z)_{ab}$, finitely many operations lead to a presentation with a generator equal in the module to $g\omega$. This is proved by induction on the length of $\omega$. If $\omega=x_i\omega'$, adjoin $g'$ with the relator $g'-gx_i$ and apply the inductive hypothesis to $g'$ and $\omega'$. If $\omega=(Z)_{ab}\omega'$ with $Z=L^{-1}$, apply the second operation to the row $v$ with $g$ in position $a$ and zero elsewhere, so that $y_b=g(Z)_{ab}$, and apply the inductive hypothesis to $y_b$ and $\omega'$. Applying this to every $g_c$ and every word of the fixed expressions, one obtains a presentation of $M$ in which each relator $\sum_{c=1}^{p_0}g_c\lambda_{kc}$ is congruent, modulo the adjoined relators, to a linear combination of generators, and each $d_k$ is the image of a linear combination of generators. After replacement of the original relators by these linear combinations the presentation of $M$ is linear, and the span $W$ of the images of its generators contains $D$. Adjoin as relators a basis of the $\fie$-linear relations among the images of the generators and eliminate generators whose images are linear combinations of the retained ones. Substituting these linear combinations in the relators preserves linearity, and the images of the remaining generators form a basis $w_1,\ldots,w_p$ of $W$.

Let $R\subset G_{\leq1}$ be the set of relators of this presentation, with $e_c$ the generator mapped to $w_c$, and let $\nu\colon G\otimes_T\Lambda\to M$ be the homomorphism of right $\Lambda$-modules with $\nu(e_c\otimes1)=w_c$. Then $\ker\nu$ is the submodule generated by the elements $g\otimes1$ with $g\in R$. Since $\nu(g\otimes1)=\mu(g)$ for $g\in G_{\leq1}$, one has $R\subset\ker\mu$, and $g\otimes1\in\ker\nu$ for every $g\in\ker\mu$. Hence $\ker\nu$ is the submodule generated by the elements $g\otimes1$ with $g\in K$, which is the kernel of the surjection $G\otimes_T\Lambda\to(G/K)\otimes_T\Lambda$. Therefore \eqref{inducedpresentation} is an isomorphism.
\end{proof}

\begin{theorem}\label{Lewinextension}
Let $\Sigma$ be a finite set of square matrices over $T=T_r$ and suppose $\Lambda=T_\Sigma$ has the finite-dimensional approximation property for right modules. Then for every finitely presented right $\Lambda$-module $M$ and every finite-dimensional subspace $D\subset M$ there is a finitely generated free submodule $P\subset M$ with $\dim M/P<\infty$ and $P\cap D=0$. The same holds with left in place of right.
\end{theorem}
\begin{proof}
Let $W$, $w_1,\ldots,w_p$, $G$, $\mu$, and $K$ be as in Lemma \ref{degreeonereduction}. The proof constructs a finite-dimensional right $\Lambda$-module $Q$ as a quotient of the right $T$-module $G$ with kernel $J$ having a free $T$-basis containing an $\fie$-basis of $\ker\mu$. Localization of $J/K$ then yields the required free submodule. Let $W_1=W+\sum_{i=1}^rWx_i=\mu(G_{\leq1})$. By the approximation property, applied to $W$ and $\{x_1,\ldots,x_r\}$, there are a finite-dimensional right $\Lambda$-module $E$ and an injective linear map $\theta\colon W_1\to E$ with $\theta(wx_i)=\theta(w)x_i$ for $w\in W$ and $1\leq i\leq r$. Let $Q\subset E$ be the $T$-submodule generated by $\theta(W)$. It is a $\Lambda$-submodule. Indeed, for $L\in\Sigma$ of size $k$, right multiplication by $L$ is a bijection of the space $E^{\oplus k}$ of rows that maps $Q^{\oplus k}$ into itself. Since $Q$ is finite-dimensional, it maps $Q^{\oplus k}$ onto itself, so right multiplication by $L^{-1}$ maps $Q^{\oplus k}$ into itself.

Let $\pi\colon G\to Q$ be the surjective homomorphism of $T$-modules with $\pi(e_c)=\theta(w_c)$, and let $J=\ker\pi$. On $G_{\leq1}$ the map $\pi$ equals $\theta\circ\mu$. Since $\theta$ is injective,
\begin{align}\label{degreeoneintersection}
J\cap G_{\leq1}=\ker\mu,\qquad K\subset J.
\end{align}
The monomials $e_c\omega$, for $1\leq c\leq p$ and $\omega$ a word in $x_1,\ldots,x_r$, form a basis of $G$. In the terminology of \cite{Lewin}, a set $B$ of monomials is a \emph{Schreier basis} of $G$ modulo $J$ if $\pi$ maps $B$ bijectively to a basis of $Q$ and $e_c\omega\in B$ whenever $e_c\omega x_i\in B$. Let $B_1$ consist of $e_1,\ldots,e_p$ together with a set of monomials $e_cx_i$ such that $\pi$ maps $B_1$ bijectively to a basis of $\pi(G_{\leq1})$. This is possible because $\pi(e_1),\ldots,\pi(e_p)$ are linearly independent. There is a Schreier basis $B\supset B_1$ of $G$ modulo $J$. Indeed, if $B'\supset B_1$ is a set of monomials closed under removal of a final letter and mapped by $\pi$ bijectively to a linearly independent set, and if $\pi(\Span B')\ne Q$, then $\pi(bx_i)\notin\pi(\Span B')$ for some $b\in B'$ and some $i$, since otherwise $\pi(\Span B')$ would be a $T$-submodule containing every $\pi(e_c)$. Then $B'\cup\{bx_i\}$ has the same properties, and the process ends because $Q$ is finite-dimensional.

For $g\in G$ let $\phi(g)$ be the unique element of $\Span B$ with $\pi(\phi(g))=\pi(g)$. Since every $e_c$ belongs to $B$, by \cite[Theorem 1, p.~460]{Lewin} the nonzero elements among $bx_i-\phi(bx_i)$, for $b\in B$ and $1\leq i\leq r$, form a basis of the free $T$-module $J$. If $e_cx_i\notin B_1$, then $\pi(e_cx_i)\in\pi(\Span B_1)$, so $e_cx_i\notin B$, $\phi(e_cx_i)\in\Span B_1$, and
\begin{align}\label{degreeoneschreier}
e_cx_i-\phi(e_cx_i)\in J\cap G_{\leq1}=\ker\mu.
\end{align}
These elements are linearly independent over $\fie$, and their number is $\dim G_{\leq1}-\dim\pi(G_{\leq1})=\dim\ker\mu$. Hence they form a basis of $\ker\mu$, and $K$ is the submodule generated by a subset of a basis of $J$. Therefore $J/K$ is a free $T$-module, of finite rank because $B$ is finite.

The homomorphism $T\to\Lambda$ is an epimorphism of rings and $\Tor_1^T(\Lambda,\Lambda)=0$ \cite[Theorems 4.1, 4.7--4.8]{Schofield}. Hence for every right $\Lambda$-module $N$ the multiplication map $N\otimes_T\Lambda\to N$, $v\otimes\lambda\mapsto v\lambda$, is an isomorphism, and $\Tor_1^T(N,\Lambda)=0$. For the second assertion, let $0\to N'\to F\to N\to0$ be an exact sequence of right $\Lambda$-modules with $F$ free. Then $\Tor_1^T(F,\Lambda)=0$, and $N'\otimes_T\Lambda\to F\otimes_T\Lambda$ is the injective map $N'\to F$, so $\Tor_1^T(N,\Lambda)=0$ by the long exact sequence of $\Tor$. Applying $-\otimes_T\Lambda$ to the exact sequence $0\to J/K\to G/K\to Q\to0$ of right $T$-modules and using \eqref{inducedpresentation}, one obtains an exact sequence of right $\Lambda$-modules
\begin{align}\label{freecofinite}
0\longrightarrow(J/K)\otimes_T\Lambda\longrightarrow M\overset{\psi}{\longrightarrow}Q\longrightarrow0,
\end{align}
in which $\psi(w_c)=\theta(w_c)$ for $1\leq c\leq p$. Let $P=\ker\psi$. It is free of finite rank, $M/P$ is isomorphic to $Q$, and $P\cap W=0$ because $\psi$ agrees with $\theta$ on $W$. The assertion for left modules follows by applying the right-module assertion to the opposite algebra, which is the universal localization of $T$ at the matrices obtained from $\Sigma$ by transposition and reversal of words in each entry.
\end{proof}

\begin{lemma}\label{Lewinequiv}
Let $\Sigma$ be a finite set of full square matrices over $T_r$ such that $\Lambda=T_\Sigma$ is stably finite. Then $\Lambda$ has the finite-dimensional approximation property for right modules if and only if every finitely presented right $\Lambda$-module contains a finitely generated free submodule of finite codimension. The same holds for left modules.
\end{lemma}
\begin{proof}
By Theorem \ref{generalrfd}, $\Lambda$ is residually finite-dimensional. The forward implication is Theorem \ref{Lewinextension} and the converse is Lemma \ref{Lewinreduction}.
\end{proof}

Theorem \ref{Lewinextension} applies to the localization at $1-xy$ in Theorem \ref{quadraticcompletion} and the localizations in Remark \ref{mixedquadratic}.

By Theorem \ref{generalrfd}, the question posed in Section \ref{introduction} is equivalent to asking whether residual finite-dimensionality implies the approximation property for universal localizations of free algebras at finitely many full matrices. Example \ref{BSexample} shows that residual finite-dimensionality does not imply the approximation property for algebras in general.

For $\Lambda$ as in Theorem \ref{Lewinextension}, let $F'$ be a finitely generated submodule of a finitely generated free right $\Lambda$-module $F$ and $D\subset F$ a finite-dimensional subspace with $D\cap F'=0$. Applying Theorem \ref{Lewinextension} to $F/F'$ and the image of $D$, and lifting a basis of the resulting free submodule to $F$, one obtains a finitely generated free submodule $F''\subset F$ with $F'\cap F''=0$, $D\cap(F'+F'')=0$, and $\dim F/(F'+F'')<\infty$. When $\Lambda$ is a free algebra or a free group algebra, $F=\Lambda$, and $\dim D\leq1$, this is \cite[Theorem 4.3]{RR}.

\section{The polygon algebra}\label{polygonsection}
In this section $\fie=\Q$. Let $m\geq3$. The polygon algebra $\cA_m$ of \cite[Definition 2.1]{BR} is the algebra generated by elements $x_{ij}$ and their inverses, for distinct $i,j\in\{1,\ldots,m\}$, subject to the relations
\begin{align}\label{triangle}
&x_{ij}x_{kj}^{-1}x_{ki}=x_{ik}x_{jk}^{-1}x_{ji},\\
\label{exchange}
&x_{j\ell}=x_{jk}x_{ik}^{-1}x_{i\ell}+x_{ji}x_{ki}^{-1}x_{k\ell},
\end{align}
where \eqref{triangle} is imposed for distinct $i,j,k$,
and \eqref{exchange} for quadruples $(i,j,k,\ell)$
that are obtained from strictly increasing quadruples by cyclic permutations.

Let $T$ be the free algebra on the $3m-4$ generators $a_i,b_i$, for $2\leq i\leq m$, and $\tau_i$, for $2\leq i\leq m-1$. For $2\leq i<j\leq m$ let $s_{ij}=s_{ji}=\sum_{k=i}^{j-1}\tau_k$, and let
\begin{align}\label{fansigma}
\Sigma=\{a_i,b_i:2\leq i\leq m\}\cup\{s_{ij}:2\leq i<j\leq m\}.
\end{align}
Put $a_1=b_1=1$ and $s_{1i}=s_{i1}=1$ for $2\leq i\leq m$.

\begin{lemma}\label{fanpresentation}
There is an isomorphism $\Psi\colon\cA_m\to T_\Sigma$ with $\Psi(x_{ij})=b_is_{ij}a_j$ for all distinct $i,j$.
\end{lemma}
\begin{proof}
For distinct $i,j\geq2$ let $\sigma_{ij}=x_{i1}^{-1}x_{ij}x_{1j}^{-1}\in\cA_m$. Relation \eqref{triangle} for $(i,j,1)$ is $\sigma_{ij}=\sigma_{ji}$. For $1<i<j<k$, relation \eqref{exchange} for $(1,i,j,k)$, multiplied on the left by $x_{i1}^{-1}$ and on the right by $x_{1k}^{-1}$, is $\sigma_{ik}=\sigma_{ij}+\sigma_{jk}$. Hence $\sigma_{ij}=\sum_{k=i}^{j-1}\sigma_{k,k+1}$ for $2\leq i<j\leq m$, and there is a homomorphism $\Phi\colon T_\Sigma\to\cA_m$ with $\Phi(a_i)=x_{1i}$, $\Phi(b_i)=x_{i1}$, and $\Phi(\tau_i)=\sigma_{i,i+1}$. It satisfies $\Phi(s_{ij})=\sigma_{ij}$ for distinct $i,j\geq2$ and $\Phi(b_is_{ij}a_j)=x_{ij}$ for all distinct $i,j$.

Let $\xi_{ij}=b_is_{ij}a_j$, a unit of $T_\Sigma$. It suffices to prove that the $\xi_{ij}$ satisfy \eqref{triangle} and \eqref{exchange}. Then there is a homomorphism $\Psi$ with $\Psi(x_{ij})=\xi_{ij}$, and each of $\Phi\circ\Psi$ and $\Psi\circ\Phi$ is the identity on generators. After cancellation of $b_i$ on the left and $a_i$ on the right, \eqref{triangle} for the $\xi_{ij}$ becomes
\begin{align}\label{striangle}
s_{ij}s_{jk}^{-1}s_{ik}=s_{ik}s_{jk}^{-1}s_{ij}.
\end{align}
If one of $i,j,k$ is $1$, the two sides are identical. Otherwise one of $s_{ij},s_{jk},s_{ik}$ is the sum of the other two, so $s_{ik}$ is a linear combination of $s_{ij}$ and $s_{jk}$, and \eqref{striangle} follows. After cancellation of $b_j$ and $a_\ell$, \eqref{exchange} is
\begin{align}\label{sexchange}
s_{j\ell}=s_{jk}s_{ik}^{-1}s_{i\ell}+s_{ji}s_{ki}^{-1}s_{k\ell}.
\end{align}
Suppose $i,j,k,\ell\geq2$. Let $u_i=\sum_{p=2}^{i-1}\tau_p$ and $d_{ij}=u_j-u_i$, so that $s_{ij}=\epsilon_{ij}d_{ij}$ with $\epsilon_{ij}$ the sign of $j-i$. For all distinct $i,j,k,\ell\geq2$,
\begin{align}\label{signedexchange}
d_{jk}d_{ik}^{-1}d_{i\ell}+d_{ji}d_{ki}^{-1}d_{k\ell}
&=d_{jk}d_{ik}^{-1}(d_{ik}+d_{k\ell})+d_{ij}d_{ik}^{-1}d_{k\ell}=d_{jk}+d_{k\ell}=d_{j\ell}.
\end{align}
Hence \eqref{sexchange} holds whenever $\epsilon_{jk}\epsilon_{ik}\epsilon_{i\ell}=\epsilon_{ji}\epsilon_{ki}\epsilon_{k\ell}=\epsilon_{j\ell}$. For a strictly increasing quadruple and its three successive
cyclic permutations obtained by moving the first entry to the last position, these three signs are all $+$, all $-$,
all $-$, and all $+$, respectively. Finally, for $1<p<q<t$
and the four cyclic permutations of $(1,p,q,t)$ taken in the same order, relation
\eqref{sexchange} is $s_{pt}=s_{pq}+s_{qt}$,
$1=(s_{pq}+s_{qt})s_{pt}^{-1}$, $s_{tp}=s_{tq}+s_{qp}$,
and $1=s_{pt}^{-1}(s_{pq}+s_{qt})$, respectively.
\end{proof}

The elements $\Phi(\tau_i)=x_{i1}^{-1}x_{i,i+1}x_{1,i+1}^{-1}$ are the angles of the fan triangulation at the vertex $1$, and the relations $\sigma_{ik}=\sigma_{ij}+\sigma_{jk}$ are \cite[Corollary 2.23]{BR}. See also \cite[Lemma 2.86]{BR}.

\begin{theorem}\label{BRinjective}
Let $m\geq3$.
\begin{enumerate}
\item\label{br1} The algebra $\cA_m$ has the finite-dimensional approximation property for left modules and for right modules. In particular it is residually finite-dimensional.
\item\label{br2} Let $T$, $\Sigma$, and $\Psi$ be as in Lemma \ref{fanpresentation}. If $h\in\cA_m$ is nonzero and $\Psi(h)$ has an expression of length $\lambda$, there is a homomorphism $\rho\colon\cA_m\to M_n(\Q)$ with $\rho(h)\ne0$ and $n\leq(3m-3)(1+\lambda)$.
\item\label{br3} For every triangulation $\Delta$ of the polygon the canonical homomorphism from $\cA_m$ to the universal field of fractions of the group algebra $\Q\mathbb T_\Delta$ of the triangle group of $\Delta$ is injective \cite[Theorem 6.6.2 and Proposition 6.15.1]{Ramani}.
\end{enumerate}
\end{theorem}
\begin{proof}
Assertions \eqref{br1} and \eqref{br2} follow from Lemma \ref{fanpresentation} and Lemma \ref{linearRFD} with $r=3m-4$. By \cite[Theorems 2.7 and 2.8]{BR} the group $\mathbb T_\Delta$ is free of rank $3m-4$, and $\cA_m$ is the universal localization of $\Q\mathbb T_\Delta$ at a set of elements. The inverted elements are full matrices of size $1$, since they are nonzero ($\cA_m\ne0$ by Lemma \ref{fanpresentation} and the scalar specialization sending the generators of $T$ to $1$). The algebra $\Q\mathbb T_\Delta$ is a free ideal ring \cite[Corollary 7.11.8]{Cohn}, and its universal field of fractions is the free skew field on $3m-4$ generators. By Lemma \ref{fanpresentation} and Remark \ref{Cohnalternative}, $\cA_m$ embeds in a skew field, so it is stably finite, and \eqref{br3} follows from Lemma \ref{stablefaithful}.
\end{proof}

Assertion \eqref{br3} of Theorem \ref{BRinjective} is stated as an expectation after \cite[Corollary 2.4]{BR} and is deduced in \cite[Proposition 2.85]{BR} from \cite[Conjecture A.18]{BR}. The proof of \eqref{br3} in Theorem \ref{BRinjective} does not require \cite[Conjecture A.18]{BR}. The embedding in \eqref{br3} and the assertion that $\cA_m$ is a free ideal ring are proved in \cite[Theorem 6.6.2 and Proposition 6.15.1]{Ramani} using a presentation by interval continuants. The corresponding embedding for compact connected unpunctured bordered surfaces with a marked point on each boundary component (at least two marked points for a disk) is established in \cite[Theorem 3.1.3 and Proposition 6.15.1]{Ramani}, proving \cite[Conjecture 3.38]{BR} for those surfaces. The intersection conjecture \cite[Conjecture 2.20]{BR}, a different assertion, is proved in \cite[Theorem 6.6.3 and Proposition 6.15.1]{Ramani}. By Theorems \ref{generalrfd} and \ref{centerradical} applied to the presentation in Lemma \ref{fanpresentation}, the residual finite-dimensionality of $\cA_m$ and the assertions of Theorem \ref{ringproperties} on its center and Jacobson radical likewise follow from stable finiteness. The approximation method establishes in addition the finite-dimensional approximation property in \eqref{br1}, the bound \eqref{br2}, and, by Theorem \ref{Lewinextension}, the existence of finitely generated free submodules of finite codimension in every finitely presented left or right $\cA_m$-module, meeting a prescribed finite-dimensional subspace trivially.

\section{Subspace configuration algebras}\label{configurationalgebrasection}

Throughout this section $2\leq n\leq m$, $I$ and $J$ denote $(n-1)$-element
subsets of $\{1,\ldots,m\}$, and $K$ denotes an $n$-element
subset of $\{1,\ldots,m\}$.

\begin{definition}\label{configuration}
Let $2\leq n\leq m$. A \emph{subspace configuration}
$(V;V_1,\ldots,V_m)$ of type $(n,m)$ is an $\fie$-vector space $V$ together with
an ordered collection $(V_1,\ldots,V_m)$ of subspaces
of $V$ such that $V=\bigoplus_{a\in K}V_a$ for every
$n$-element subset $K\subset\{1,\ldots,m\}$.
A morphism from a subspace configuration $(V;V_1,\ldots,V_m)$
of type $(n,m)$ to a subspace configuration
$(W;W_1,\ldots,W_m)$ of the same type is a linear map
$f\colon V\to W$ such that $f(V_a)\subset W_a$
for every $1\leq a\leq m$.
\end{definition}

\begin{definition}\label{configdef}
Let $2\leq n\leq m$. The \emph{subspace configuration algebra}
$R_n^m$ is the algebra generated by elements $e_I^a$,
indexed by subsets $I\subset\{1,\ldots,m\}$ with $|I|=n-1$
and elements $a\in\{1,\ldots,m\}\setminus I$,
subject to the relations
\begin{align}\label{decomp}
\sum_{a\in K}e_{K\setminus\{a\}}^a
&=1&&\text{for all }K\subset\{1,\ldots,m\}
\text{ with }|K|=n,\\
\label{annrel}
e_I^ae_J^b
&=0&&\text{whenever }a\in J.
\end{align}
\end{definition}

Subspace configurations of type $(2,4)$ are quadruples of
subspaces any two of which are complementary, called
nondegenerate quadruples in \cite{KP}. Their classification
is a restricted case of the four subspace problem \cite{GP}.
The algebra presented in \cite[Proposition 1]{KP} is the
opposite algebra of $R_2^4$ under the correspondence of
its generator $e_{ij}$ with $e_{\{j\}}^i$.
Lemma \ref{category} generalizes \cite[Proposition 1]{KP}.

\begin{lemma}\label{category}
For a right $R_n^m$-module $V$ and $1\leq a\leq m$, the subspace $V_a=Ve_I^a$ is independent of the choice of $(n-1)$-element subset $I\subset\{1,\ldots,m\}\setminus\{a\}$. Then $(V;V_1,\ldots,V_m)$ is a subspace configuration of type $(n,m)$, and $e_I^a$ acts as the projection onto $V_a$ with kernel $\bigoplus_{i\in I}V_i$. The assignment $V\mapsto(V;V_1,\ldots,V_m)$ is an isomorphism from the category of right $R_n^m$-modules to the category of subspace configurations of type $(n,m)$ that preserves underlying vector spaces.
\end{lemma}
\begin{proof}
If $a\notin I\cup J$, multiplying \eqref{decomp} for $K=J\cup\{a\}$ on the left by $e_I^a$ and using \eqref{annrel} one obtains
\begin{align}\label{sameimage}
e_I^ae_J^a=e_I^a.
\end{align}
Taking $J=I$ in \eqref{sameimage} shows that $e_I^a$ is idempotent. By \eqref{sameimage}, $Ve_I^a\subset Ve_J^a$, and exchanging $I$ and $J$ gives the reverse inclusion. For each $K$ the idempotents $e_{K\setminus\{a\}}^a$, $a\in K$, are pairwise orthogonal by \eqref{annrel} and their sum is $1$ by \eqref{decomp}. Hence $V=\bigoplus_{a\in K}V_a$, and right multiplication by $e_{K\setminus\{a\}}^a$ is the projection onto $V_a$ with kernel $\bigoplus_{i\in K\setminus\{a\}}V_i$. Conversely, for a subspace configuration $(V;V_1,\ldots,V_m)$ of type $(n,m)$ let $e_I^a$ act on the right as the projection onto $V_a$ with kernel $\bigoplus_{i\in I}V_i$. Then \eqref{decomp} holds, and \eqref{annrel} holds because $V_a$ is contained in the kernel of $e_J^b$ when $a\in J$. The constructions are mutually inverse. A linear map $f\colon V\to W$ intertwines the projections if and only if $f(V_a)\subset W_a$ for every $1\leq a\leq m$, which is precisely the condition of Definition \ref{configuration} on morphisms.
\end{proof}

If $m=n$, the generators of $R_n^n$ are $n$ pairwise orthogonal idempotents with sum $1$ by \eqref{decomp} and \eqref{annrel}, and $R_n^n$ is isomorphic to $\fie^n$. It has the approximation property by Lemma \ref{moduleapprox}, since all its finitely presented modules are finite-dimensional.

\begin{definition}\label{normalizedconfig}
Let $m>n\geq2$ and $N=(n-1)(m-n-1)$. Let $T$ be the free algebra on the $N$ generators $t_{ia}$, for $2\leq i\leq n$ and $n+2\leq a\leq m$. Let $C$ be the $m\times n$ matrix over $T$ with rows $C_1,\ldots,C_m$, where $C_1,\ldots,C_n$ are the rows of $I_n$,
\begin{align}\label{configmatrix}
C_{n+1}=(1,1,\ldots,1),\qquad C_a=(1,t_{2a},\ldots,t_{na})\quad\text{for }n+2\leq a\leq m.
\end{align}
Let $C_K$ be the $n\times n$ matrix with rows $C_a$, $a\in K$, in increasing order of $a$. The \emph{normalized configuration algebra} is $A_n^m=T_\Sigma$ with $\Sigma=\{C_K:K\subset\{1,\ldots,m\},\ |K|=n\}$.
\end{definition}

When the ground field is to be indicated explicitly, these algebras are denoted by $R_n^m(\fie)$ and $A_n^m(\fie)$.

\begin{lemma}\label{reduction}
Let $m>n\geq2$ and let $T$ and $C$ be as in Definition \ref{normalizedconfig}. For every $n$-element subset $K\subset\{1,\ldots,m\}$ there are invertible matrices $P_K,Q_K$ over $T$ such that $P_KC_KQ_K=\operatorname{diag}(I_{n-k},L_K)$, where $0\leq k\leq n$ and $L_K$ is an affine pencil of size $k$ with surjective coefficient map if $k>0$, and the empty matrix if $k=0$. Consequently $A_n^m$ is the universal localization of $T$ at the pencils $L_K$ of positive size.
\end{lemma}

\begin{proof}
Let $K_0=K\cap\{1,\ldots,n\}$ and $K_1=K\setminus K_0$. Subtracting left multiples of the rows $C_a$, $a\in K_0$, from the rows $C_a$, $a\in K_1$, and permuting rows and columns, one obtains $\operatorname{diag}(I_{|K_0|},M)$, where $M$ is the submatrix of $C$ with rows in $K_1$ and columns in $J_0=\{1,\ldots,n\}\setminus K_0$. If $K_1$ is empty, the matrix $C_K$ is $I_n$. Otherwise the reductions of $M$ depend on whether $n+1\in K_1$ and $1\in J_0$. If $n+1\notin K_1$ and $1\notin J_0$, then $M=(t_{ia})$ for $a\in K_1$ and $i\in J_0$. If $n+1\notin K_1$ and $1\in J_0$, fix $b\in K_1$, subtract row $b$ from the other rows, and then subtract right multiples of column $1$ from the other columns to eliminate the remaining entries of row $b$. The result is $\operatorname{diag}(1,M')$ with $M'=(t_{ia}-t_{ib})$ for $a\in K_1\setminus\{b\}$ and $i\in J_0\setminus\{1\}$. If $n+1\in K_1$ and $1\notin J_0$, fix $j\in J_0$, subtract column $j$ from the other columns, and then subtract left multiples of row $n+1$ from the other rows to eliminate the remaining entries of column $j$. The result is $\operatorname{diag}(1,M')$ with $M'=(t_{ia}-t_{ja})$ for $a\in K_1\setminus\{n+1\}$ and $i\in J_0\setminus\{j\}$. If $n+1\in K_1$ and $1\in J_0$, subtract row $n+1$ from the other rows and then column $1$ from the other columns. The result is $\operatorname{diag}(1,M')$ with $M'=(t_{ia}-1)$ for $a\in K_1\setminus\{n+1\}$ and $i\in J_0\setminus\{1\}$. In each case, if the block remaining after removal of the identity blocks has positive size, it is an affine pencil in which, for every position $(a,i)$, the variable $t_{ia}$ occurs with coefficient $1$ in the entry in that position and in no other entry. Hence the image of its coefficient map contains every matrix unit, and the coefficient map is surjective. All operations are multiplications by invertible matrices over $T$. Hence a homomorphism from $T$ sends $C_K$ to an invertible matrix if and only if either $L_K$ has size zero or its image is invertible.
\end{proof}

In Lemma \ref{reduction}, the pencils $L_K$ of positive size have surjective coefficient maps, whereas the pencils $C_K$ need not. For $n=2$ the pencils $L_K$ of positive size are, up to signs, $t_a$ and $t_a-1$, for $4\leq a\leq m$, and $t_a-t_b$, for $4\leq a<b\leq m$, where $t_a=t_{2a}$. If $N=0$ then $A_n^m=\fie$. The rows $C_1,\ldots,C_{n+1}$ form the standard projective frame. Over a skew field, the entries of $CC_K^{-1}$, which express the rows of $C$ in terms of the rows $C_a$, $a\in K$, are right quasi-Pl\"ucker coordinates of $C$ in the sense of \cite[Section 4.5]{GGRW}, which are noncommutative analogues of ratios of Pl\"ucker coordinates introduced in \cite{GR}. The corresponding statement for columns and left quasi-Pl\"ucker coordinates is \cite[Proposition 4.9.4]{GGRW}. For $n=2$ the associated noncommutative cross-ratios are studied in \cite{Retakh}.

\begin{theorem}\label{matrixstructure}
Let $m>n\geq2$. There is an isomorphism $R_n^m\to M_n(A_n^m)$ sending $e_I^a$ to $C_K^{-1}E_{pp}C_K$, where $K=I\cup\{a\}$, $a$ is the $p$th element of $K$ in increasing order, and $E_{pp}$ is the diagonal matrix unit. Every subspace configuration of type $(n,m)$ is isomorphic to a configuration $(U^{\oplus n};UC_1,\ldots,UC_m)$, where $U$ is a right $A_n^m$-module and $UC_a=\{uC_a:u\in U\}$. Two such configurations are isomorphic if and only if the corresponding $A_n^m$-modules are isomorphic.
\end{theorem}

\begin{proof}
Let $A=A_n^m$. For a right $A$-module $U$ let $V=U^{\oplus n}$, regarded as rows, and $V_a=\{uC_a:u\in U\}$. For each $K$ the map from the direct sum of copies of $U$ indexed by $K$, in increasing order, to $V$ sending $(u_a)_{a\in K}$ to $\sum_{a\in K}u_aC_a$ is right multiplication by $C_K$, which is bijective. Hence $(V;V_1,\ldots,V_m)$ is a subspace configuration of type $(n,m)$. This defines a functor from right $A$-modules to subspace configurations of type $(n,m)$, sending a homomorphism $f$ to $f^{\oplus n}$.

Conversely, let $(V;V_1,\ldots,V_m)$ be a subspace configuration of type $(n,m)$, and put $U=V_{n+1}$. For $1\leq i\leq n$, by the decomposition of $V$ indexed by $\{1,\ldots,n+1\}\setminus\{i\}$, the projection of $V$ onto $V_i$ with kernel $\bigoplus_{1\leq l\leq n,\,l\ne i}V_l$ restricts to an isomorphism $V_{n+1}\to V_i$. By means of these isomorphisms $V$ is identified with $U^{\oplus n}$ so that $V_a=UC_a$ for $a\leq n+1$. For $a\geq n+2$, by the decomposition indexed by $\{2,\ldots,n,a\}$, the projection onto the first coordinate restricts to an isomorphism $V_a\to U$, so there are unique operators $\tau_{2a},\ldots,\tau_{na}$ on $U$, written on the right, with $V_a=\{(u,u\tau_{2a},\ldots,u\tau_{na}):u\in U\}$. With $t_{ia}$ acting as $\tau_{ia}$, $U$ is a right $T$-module with $V_a=UC_a$ for $1\leq a\leq m$, and the direct sum condition is equivalent to the condition that right multiplication by each $C_K$ is bijective on $U^{\oplus n}$, so $U$ is a right $A$-module. A linear map $U^{\oplus n}\to U'^{\oplus n}$ sending the coordinate summands and the diagonal of the first configuration into those of the second is $f^{\oplus n}$ for a unique linear map $f$, and it sends $V_a$ into $V_a'$ for all $a\geq n+2$ if and only if $f$ is a homomorphism of $T$-modules, equivalently of $A$-modules.

By Lemma \ref{category} there is therefore an equivalence $\Xi$ from right $A$-modules to right $R_n^m$-modules such that the underlying vector space of $\Xi(U)$ is naturally isomorphic to $U^{\oplus n}$. For an algebra $H$, let $\omega_H$ be the forgetful functor from right $H$-modules to vector spaces. Every natural endomorphism $\eta$ of $\omega_H$ is right multiplication by $\eta_H(1)$, because $\eta$ commutes with the homomorphisms $H\to U$, $h\mapsto uh$. Hence the algebra of natural endomorphisms of $\omega_H$ is the opposite algebra $H^{\mathrm{op}}$, and that of $\omega_A^{\oplus n}$ is $M_n(A^{\mathrm{op}})$. Since $\omega_{R_n^m}\circ\Xi$ is isomorphic to $\omega_A^{\oplus n}$ and $\Xi$ is an equivalence, $(R_n^m)^{\mathrm{op}}$ is isomorphic to $M_n(A^{\mathrm{op}})$, which is isomorphic to $M_n(A)^{\mathrm{op}}$ by transposition. The isomorphism sends $e_I^a$ to $C_K^{-1}E_{pp}C_K$, which acts on $U^{\oplus n}$ as the projection onto $UC_a$ with kernel $\bigoplus_{i\in I}UC_i$.
\end{proof}

In particular, $A_2^4$ is isomorphic to
$\fie[t,t^{-1},(1-t)^{-1}]$, and Theorem \ref{matrixstructure}
recovers the normal form of \cite[Section 2]{KP}.
Every subspace configuration of type $(2,4)$ is isomorphic to
$(U^{\oplus2};U\oplus0,0\oplus U,\{(u,u):u\in U\},
\{(u,ut):u\in U\})$ for an operator $t$ on $U$ such that
$t$ and $1-t$ are invertible. Two configurations of this
form are isomorphic if and only if their operators are
similar. By \cite[Theorem 2]{KP}, the operator $t$ is
similar to the restriction to the first subspace of
a cross-ratio of the quadruple.

\begin{theorem}\label{configtheorem}
Let $m>n\geq2$ and $N=(n-1)(m-n-1)$.
\begin{enumerate}
\item\label{ct1} The algebras $A_n^m$ and $R_n^m$ have the finite-dimensional approximation property for left modules and for right modules.
\item\label{ct2} The canonical homomorphism from $A_n^m$ to the free skew field on $N$ generators is injective, $A_n^m$ is a free ideal ring, and $R_n^m$ is a prime ring.
\end{enumerate}
\end{theorem}
\begin{proof}
By Lemma \ref{reduction}, Theorem \ref{pencilapprox} and Lemma \ref{linearfaithful} apply to $A=A_n^m$. A matrix algebra over a domain is prime. It remains to prove \eqref{ct1} for $M_n(A)$. The Morita equivalence $U\mapsto U^{\oplus n}$ from right $A$-modules to right $M_n(A)$-modules preserves finite presentation and finite-dimensionality in both directions. Applying \eqref{ma2} of Lemma \ref{moduleapprox} to a nonzero coordinate $u$ of a vector of $U^{\oplus n}$ gives a homomorphism $\phi$ to a finite-dimensional $A$-module with $\phi(u)\ne0$. Hence $\phi^{\oplus n}$ separates the vector from zero and \eqref{ma2} holds for $M_n(A)$. The argument for left modules is the same.
\end{proof}

For $m>n\geq2$, by Theorems \ref{configtheorem} and \ref{Lewinextension}, every finitely presented right $A_n^m$-module $M$ contains, for every finite-dimensional subspace $D\subset M$, a finitely generated free submodule $P$ with $\dim M/P<\infty$ and $P\cap D=0$. The same holds for right $R_n^m$-modules with free replaced by projective. Indeed, if $U$ is a finitely presented right $A_n^m$-module, $D\subset U^{\oplus n}$ is finite-dimensional, and $P\subset U$ is a free submodule of finite rank and finite codimension meeting the sum of the coordinate projections of $D$ trivially, then $P^{\oplus n}$ meets $D$ trivially, has finite codimension, and is a direct sum of finitely many copies of the projective right $M_n(A_n^m)$-module of rows of length $n$ over $A_n^m$. The same holds for left modules.

\begin{theorem}\label{freeproduct}
For $m\geq3$ the polygon algebra $\cA_m$ is isomorphic to the free product over $\Q$ of $A_2^m(\Q)$ and the group algebra of a free group of rank $2m-1$.
\end{theorem}
\begin{proof}
Let $T$ and $\Sigma$ be the free algebra and set of affine polynomials used in Lemma \ref{fanpresentation}. Let $T'$ be the free algebra over $\Q$ on $a_i,b_i$, for $2\leq i\leq m$, $h$, and $t_4,\ldots,t_m$, put $t_2=0$ and $t_3=1$, and let
\begin{align}\label{normalizedsigma}
\Sigma'=\{a_i,b_i:2\leq i\leq m\}\cup\{h\}\cup\{t_j-t_i:2\leq i<j\leq m,\ (i,j)\ne(2,3)\}.
\end{align}
By the description of $A_2^m$ following Lemma \ref{reduction}, the universal property of localization, and the universal property of the free product, $T'_{\Sigma'}$ is the free product in the statement. The homomorphism $T\to T'_{\Sigma'}$ that fixes $a_i,b_i$ and sends $\tau_i$ to $h(t_{i+1}-t_i)$ sends $s_{ij}$ to the unit $h(t_j-t_i)$, so it extends to a homomorphism $T_\Sigma\to T'_{\Sigma'}$. The homomorphism $T'\to T_\Sigma$ that fixes $a_i,b_i$ and sends $h$ to $\tau_2$ and $t_j$ to $\tau_2^{-1}s_{2j}$ sends $t_j-t_i$ to the unit $\tau_2^{-1}s_{ij}$ for $2\leq i<j\leq m$, so it extends to a homomorphism $T'_{\Sigma'}\to T_\Sigma$. The two composites fix the generators of the respective free algebras and hence, by uniqueness of the extensions, are the identity on their localizations. Apply Lemma \ref{fanpresentation}.
\end{proof}

For related decompositions of $\cA_m$ see \cite[Proposition 2.34]{BR}. In \cite[Section 6.6.1, Theorem 6.6.2, and Proposition 6.15.1]{Ramani}, normalization along the boundary path gives a free product of the group algebra of a free group of rank $2m-2$ and a localization of a free algebra on $m-2$ generators at interval continuants.

\begin{theorem}\label{configabelianization}
For $m>n\geq2$, let $\mathscr U$ be the open subset of $(\mathbb P^{n-1}_\fie)^m$ of ordered configurations of $m$ points in linear general position, meaning that every $n$ points span $\mathbb P^{n-1}_\fie$. The abelianization of $A_n^m$ is the coordinate ring of the geometric quotient of $\mathscr U$ by the diagonal action of $\operatorname{PGL}_{n,\fie}$. For $n=2$ the geometric quotient is $M_{0,m}$, the moduli space of ordered configurations of $m$ distinct points of the projective line modulo projective equivalence.
\end{theorem}
\begin{proof}
The abelianization of $A_n^m$ is the localization of the polynomial algebra $\fie[t_{ia}]$ at the minors $\det C_K$, because a square matrix over a commutative ring is invertible if and only if its determinant is invertible. It is the coordinate ring of the principal open subset $Y\subset\mathbb A^N_\fie$ defined by $\prod_{K\subset\{1,\ldots,m\},\ |K|=n}\det C_K\ne0$. Let $\operatorname{PGL}_{n,\fie}$ act on the right on points of $\mathbb P^{n-1}_\fie$ represented by rows, and diagonally on $\mathscr U$. The nonvanishing of the minors $\det C_K$ is the condition of linear general position for the rows of $C$, so these rows define a morphism $\iota\colon Y\to\mathscr U$. Let $u\in\mathscr U$ be a point over an extension field of $\fie$ and let $B$ be a matrix over that field whose rows represent the first $n$ points of $u$. Right multiplication by $B^{-1}$ sends these points to the coordinate points. It sends a row representing the $(n+1)$st point to a row $(b_1,\ldots,b_n)$ with every $b_i$ nonzero by general position, and further right multiplication by $\operatorname{diag}(b_1^{-1},\ldots,b_n^{-1})$ sends that point to the point spanned by $C_{n+1}$. For $a\geq n+2$ the image of the $a$th point is not in the span of the second through $n$th coordinate points, by general position, so it is spanned by a unique row with first coordinate $1$. The entries of these rows are the coordinates $t_{ia}$ of a point $\nu(u)\in Y$. Let $g(u)$ be the inverse of the class of $B^{-1}\operatorname{diag}(b_1^{-1},\ldots,b_n^{-1})$, so that $u=\iota(\nu(u))\cdot g(u)$. The formulas are regular on open subsets of $\mathscr U$ on which homogeneous representatives can be chosen. Replacing $B$ by $DB$, with $D$ an invertible diagonal matrix, and the representative of the $(n+1)$st point by its product with a nonzero scalar $c$ multiplies $B^{-1}\operatorname{diag}(b_1^{-1},\ldots,b_n^{-1})$ by $c^{-1}$. The normalized rows representing the remaining points are independent of their representatives. Hence the formulas define morphisms $\nu\colon\mathscr U\to Y$ and $g\colon\mathscr U\to\operatorname{PGL}_{n,\fie}$. A projective transformation fixing the $n+1$ points of the standard frame is the identity, so $\nu(\iota(t)\cdot h)=t$ and $g(\iota(t)\cdot h)=h$ for $t\in Y$ and $h\in\operatorname{PGL}_{n,\fie}$. Hence $(t,h)\mapsto\iota(t)\cdot h$ is an isomorphism $Y\times\operatorname{PGL}_{n,\fie}\to\mathscr U$ with inverse $u\mapsto(\nu(u),g(u))$, which intertwines right translation on the second factor with the diagonal action. Thus $\mathscr U$ is a trivial $\operatorname{PGL}_{n,\fie}$-torsor over $Y$, and $Y$ is the geometric quotient. For $n=2$ its coordinate ring is the localization of $\fie[t_4,\ldots,t_m]$ at the elements $t_a$ and $t_a-1$ for $4\leq a\leq m$, and $t_a-t_b$ for $4\leq a<b\leq m$, the coordinate ring of $M_{0,m}$.
\end{proof}

\section{Simple representations and ring structure}\label{simplerepresentations}
By Theorems \ref{generalrfd} and \ref{centerradical}, a stably finite universal localization of a free algebra on at least two generators at finitely many full matrices is residually finite-dimensional with center the ground field. If the field is infinite, the representations separating points can be chosen surjective, as used in Theorem \ref{simpleconfigurations} to construct simple subspace configurations.
\begin{theorem}\label{centerradical}
Let $r\geq2$, let $\Sigma$ be a finite set of full square matrices over $T=T_r$, and suppose $\Lambda=T_\Sigma$ is stably finite.
\begin{enumerate}
\item\label{cr1} The center of $\Lambda$ is $\fie$.
\item\label{cr2} If $\fie$ is infinite, then for every nonzero $h\in\Lambda$ there are $d\geq1$ and a surjective homomorphism $\rho\colon\Lambda\to M_d(\fie)$ with $\rho(h)\ne0$.
\item\label{cr3} If $\fie$ is infinite and there are an extension field $\fie'$ of $\fie$ and $c\in\fie'^r$ such that $L(c)$ is invertible for every $L\in\Sigma$, then for every $d\geq1$ there is a surjective homomorphism $\Lambda\to M_d(\fie)$.
\end{enumerate}
\end{theorem}
\begin{proof}
By Theorem \ref{generalrfd}, $\Lambda$ is residually finite-dimensional. Suppose first that $\fie$ is infinite. For $d\geq1$ let $\delta_d(X)=\prod_{L\in\Sigma}\det L(X)$, a polynomial in the entries of $X\in M_d(\fie)^r$, and let $\mathscr V_d$ be the set of $X$ with $\delta_d(X)\ne0$. The homomorphisms $\Lambda\to M_d(\fie)$ are the maps $\rho_X$, $X\in\mathscr V_d$, with $\rho_X(x_i)=X_i$. For $h\in\Lambda$ there is $p\geq0$ such that the entries of $\delta_d(X)^p\rho_X(h)$ are polynomials in the entries of $X$. The matrices $X_1,X_2$ generate the algebra $M_d(\fie)$ if and only if the products of at most $d^2$ factors from $\{X_1,X_2\}$ span it, that is, if and only if some minor of size $d^2$ of the matrix of coordinates of these products is nonzero. If $X_1$ is diagonal with distinct diagonal entries and every entry of $X_2$ is $1$, then $X_1$ and $X_2$ generate $M_d(\fie)$, since the algebra generated by $X_1$ contains the diagonal matrix units $E_{ii}$, and $E_{ii}X_2E_{jj}=E_{ij}$. Hence one of these minors is a nonzero polynomial $\gamma_d$, and $\rho_X$ is surjective for every $X$ with $\delta_d(X)\gamma_d(X)\ne0$. If $\mathscr V_d$ is nonempty, then $\delta_d\gamma_d$ is a nonzero polynomial. If $h\ne0$, there are $d$ and $X^0\in\mathscr V_d$ with $\rho_{X^0}(h)\ne0$. Then some entry of $\delta_d^p\rho_X(h)$ is a nonzero polynomial $f$, and for $X$ with $f(X)\delta_d(X)\gamma_d(X)\ne0$ the homomorphism $\rho_X$ is surjective and $\rho_X(h)\ne0$. This is \eqref{cr2}. Under the hypothesis of \eqref{cr3}, the scalar extension of $\delta_d$ to $\fie'$ is nonzero at $(c_1I_d,\ldots,c_rI_d)$, so $\delta_d\gamma_d$ is a nonzero polynomial for every $d\geq1$, and there is $X$ with $\delta_d(X)\gamma_d(X)\ne0$.

Let $z$ be in the center of $\Lambda$, and let $d$ be such that $\mathscr V_d$ is nonempty. If $\delta_d(X)\gamma_d(X)\ne0$, then $\rho_X(z)$ is in the center of $M_d(\fie)$. Hence the off-diagonal entries of $\delta_d^p\rho_X(z)$ and the differences of its diagonal entries are polynomials vanishing wherever $\delta_d\gamma_d$ does not, so they are zero, and $\rho_X(z)=\zeta(X)I_d$ for all $X\in\mathscr V_d$. For $X\in\mathscr V_d$ and $X'\in\mathscr V_{d'}$ the direct sum $X\oplus X'$ belongs to $\mathscr V_{d+d'}$ and $\rho_{X\oplus X'}(z)=\rho_X(z)\oplus\rho_{X'}(z)$, so $\zeta(X)=\zeta(X')$. Hence there is $\zeta\in\fie$ with $\rho(z-\zeta)=0$ for every finite-dimensional representation $\rho$, and $z=\zeta$. This proof of \eqref{cr1} uses only $r\geq2$, that $\fie$ is infinite, and that $\Lambda$ is residually finite-dimensional.

Suppose $\fie$ is finite, with algebraic closure $\overline\fie$. The algebra $\overline\fie\otimes_\fie\Lambda$ is the universal localization at $\Sigma$ of the free algebra over $\overline\fie$. It is residually finite-dimensional over $\overline\fie$. Indeed, a nonzero element of it is $\sum_{i=1}^tc_i\otimes h_i$ with $h_1,\ldots,h_t\in\Lambda$ linearly independent over $\fie$ and $c_1,\ldots,c_t\in\overline\fie$ not all zero. Since $\Lambda$ is residually finite-dimensional, there is a direct sum $\rho\colon\Lambda\to M_d(\fie)$ of finitely many finite-dimensional representations that is injective on the span of $h_1,\ldots,h_t$, and the image $\sum_{i=1}^tc_i\rho(h_i)$ of this element under the extension of $\rho$ to $\overline\fie\otimes_\fie\Lambda$ is nonzero. If $z$ is in the center of $\Lambda$, then $1\otimes z$ is in the center of $\overline\fie\otimes_\fie\Lambda$, so by the infinite case $1\otimes z=\zeta\otimes1$ for some $\zeta\in\overline\fie$, which implies $z\in\fie$.
\end{proof}

For simultaneous simple quotients of modules with finite square presentations over free algebras on at least two generators with some of the generators inverted, after extension to an algebraic closure, see \cite[Lemma 2.3.2]{Ramani}.

\begin{theorem}\label{ringproperties}
\noindent
\begin{enumerate}
\item\label{rp1} For $m\geq3$, the center of $\cA_m$ is $\Q$, $\Jac(\cA_m)=0$, and for every $d\geq1$ there is a surjective homomorphism $\cA_m\to M_d(\Q)$.
\item\label{rp2} For $m>n\geq2$, let $N=(n-1)(m-n-1)$. Then $\Jac(R_n^m)=0$, and the center of $R_n^m$ consists of scalar multiples of the identity if $N\ne1$ and is isomorphic to $\fie[t,t^{-1},(1-t)^{-1}]$ if $N=1$. If $\fie$ is infinite and $N\geq2$, then for every $d\geq1$ there are surjective homomorphisms $A_n^m\to M_d(\fie)$ and $R_n^m\to M_{nd}(\fie)$.
\item\label{rp3} The algebras $\cA_m$, for $m\geq3$, and $A_n^m$, for $m>n\geq2$, are free ideal rings, and $R_n^m$ is hereditary for $m\geq n\geq2$. For $m\geq3$, the algebra $\cA_m$ contains a free algebra on two generators, and so does $R_n^m$ when $m>n\geq2$ and $(n-1)(m-n-1)\geq2$.
\end{enumerate}
\end{theorem}
\begin{proof}
For $\cA_m$ use Lemma \ref{fanpresentation}. The elements of $\Sigma$ in \eqref{fansigma} are nonzero, hence full, and they are invertible under the specialization of all the generators of $T$ to $1$. Also $r=3m-4\geq5$ and $\cA_m$ is stably finite by Theorem \ref{BRinjective}. Hence \eqref{rp1} follows from Theorem \ref{generalrfd} and Theorem \ref{centerradical}. For $m>n\geq2$ put $A=A_n^m$ and $N=(n-1)(m-n-1)$. The center of $M_n(A)$ consists of scalar matrices with entries in the center of $A$, and $\Jac(M_n(A))=M_n(\Jac(A))$. If $N=0$ then $A_n^m=\fie$. If $N\geq1$, then by Lemma \ref{reduction} and Lemma \ref{linearfaithful}, $A_n^m$ is a stably finite universal localization of a free algebra on $N$ generators at finitely many full matrices. Hence $\Jac(A_n^m)=0$ by Theorem \ref{generalrfd}, and the center of $A_n^m$ is $\fie$ by Theorem \ref{centerradical} if $N\geq2$. By Lemma \ref{reduction}, for every $K$ there is a scalar specialization at which $C_K$ is invertible (one at which $L_K$ is the identity if $L_K$ has positive size). Thus each $\det C_K$ over the commutative polynomial ring in the $t_{ia}$ is nonzero. Hence $\prod_{K\subset\{1,\ldots,m\},\ |K|=n}\det C_K$ is a nonzero polynomial. If $\fie$ is infinite it has a nonzero value at a point of $\fie^N$, and if moreover $N\geq2$, Theorem \ref{centerradical}\eqref{cr3} with $\fie'=\fie$ gives surjective homomorphisms $A_n^m\to M_d(\fie)$, which induce surjective homomorphisms $M_n(A_n^m)\to M_{nd}(\fie)$. If $N=1$ then $(n,m)=(2,4)$ and $A_2^4=\fie[t,t^{-1},(1-t)^{-1}]$. Hence \eqref{rp2} holds. By Lemmas \ref{fanpresentation}, \ref{reduction}, and \ref{linearfaithful}, $\cA_m$ and $A_n^m$ are free ideal rings. For $\cA_m$ see also \cite[Theorem 6.6.2 and Proposition 6.15.1]{Ramani}. Matrix algebras over free ideal rings are hereditary, as is $R_n^n\cong\fie^n$. For a set $\Sigma$ of full matrices, the injectivity of $T_r\to\cF_r(\fie)$ implies that of $T_r\to (T_r)_\Sigma$. If $r\geq2$ then $T_r$ contains a free algebra on two generators. For $R_n^m$ use the embedding of $A_n^m$ as scalar matrices in $M_n(A_n^m)$.
\end{proof}

By \eqref{rp3} of Theorem \ref{ringproperties}, the algebras $\cA_m$ for $m\geq3$ and $R_n^m$ for $m>n\geq2$ and $(n-1)(m-n-1)\geq2$ satisfy no polynomial identity and have exponential growth.

For configurations of lines, the moduli space is described in Theorem \ref{configabelianization}. For subspaces of arbitrary finite dimension, simple configurations are obtained using the surjections in Theorem \ref{ringproperties}.

\begin{theorem}\label{simpleconfigurations}
Let $m>n\geq2$, $N=(n-1)(m-n-1)$, and $d\geq1$. Evaluation on the $t_{ia}$ identifies the set $\mathscr R_d$ of homomorphisms $A_n^m\to M_d(\fie)$ with a Zariski open subset of $M_d(\fie)^N$. The isomorphism classes of subspace configurations $(V;V_1,\ldots,V_m)$ of type $(n,m)$ with $\dim V_a=d$ for $1\leq a\leq m$ correspond to the simultaneous conjugation orbits of $GL_d(\fie)$ on $\mathscr R_d$. The surjective homomorphisms form a Zariski open subset of $\mathscr R_d$, nonempty if $\fie$ is infinite and $N\geq2$. The configurations corresponding to surjections are simple objects in the category of configurations of type $(n,m)$, with endomorphism algebra $\fie$.
\end{theorem}
\begin{proof}
The homomorphisms $A_n^m\to M_d(\fie)$ correspond to the $\fie$-points of the Zariski open subset of the affine space of matrix collections $X=(X_{ia})$, $2\leq i\leq n$ and $n+2\leq a\leq m$, defined by $\prod_{K\subset\{1,\ldots,m\},\ |K|=n}\det C_K(X)\ne0$. By Theorem \ref{matrixstructure}, orbits of simultaneous conjugation correspond to the asserted isomorphism classes of configurations in dimension $nd$. The image of each homomorphism is the algebra generated by the $X_{ia}$, because the inverse of $C_K(X)$ is a polynomial in $C_K(X)$ by the Cayley--Hamilton theorem and therefore has blocks in that algebra. Surjectivity is thus a Zariski open condition, expressed by the nonvanishing of some minor of size $d^2$ of the matrix of coordinates of words of length at most $d^2$ in the $X_{ia}$, including the empty word. If $\fie$ is infinite and $N\geq2$, the open subset has an $\fie$-point by \eqref{rp2} of Theorem \ref{ringproperties}. Since the standard $d$-dimensional right $M_d(\fie)$-module is simple with endomorphism algebra $\fie$, the assertion on the corresponding configurations follows from Lemma \ref{category} and Theorem \ref{matrixstructure}.
\end{proof}

\medskip
\noindent\textbf{Funding.} This work was supported in part by Project PID2024-156578NB-I00 funded by MICIU/AEI/10.13039/501100011033/FEDER, EU.

\medskip
\noindent\textbf{Use of AI tools.} I used the large language model tools ChatGPT (OpenAI) and Claude (Anthropic) for exposition, organization, literature searches, proposing lemmas, proof checking, citation checking, and revision.

\end{document}